\documentclass[10pt,reqno,a4paper]{amsart}
\normalfont
\DeclareTextCommand{\k}{OT1}[1]{%
	{\fontencoding{T1}\selectfont\k{#1}}%
}

\usepackage[margin=1in]{geometry}
\usepackage{amsmath,amssymb,amsthm,mathtools}
\usepackage{esint}
\usepackage{enumitem,cite}
\usepackage{xcolor}
\usepackage{hyperref}
\numberwithin{equation}{section}
\newtheorem{theorem}{Theorem}[section]
\newtheorem{proposition}[theorem]{Proposition}
\newtheorem{lemma}[theorem]{Lemma}

\newtheorem{assumption}[theorem]{Assumption}

\theoremstyle{definition}
\newtheorem{definition}[theorem]{Definition}
\newtheorem{remark}[theorem]{Remark}

\newcommand{\T}{\mathbb T}
\newcommand{\R}{\mathbb R}
\newcommand{\Z}{\mathbb Z}

\newcommand{\E}{\mathbb E}

\newcommand{\norm}[1]{\lVert #1\rVert}

\DeclareMathOperator{\tr}{tr}
\DeclareMathOperator{\diver}{div}
\DeclareMathOperator{\curl}{curl}

\DeclareMathOperator{\supp}{supp}

\allowdisplaybreaks
\numberwithin{equation}{section}
\title[Dual Cascade Flux Laws for the Stochastic CHM Equation]{Dual Cascade Flux Laws for the Stochastic Charney--Hasegawa--Mima Equation}

\makeatletter
\let\oldmaketitle\maketitle
\renewcommand{\maketitle}{%
	\vspace*{-0.8cm}%
	\oldmaketitle}
\makeatother
\makeatletter
\renewcommand{\l@section}{%
  \@tocline{1}{0pt}{0.1em}{}{}%
}
\makeatother


\hypersetup{
	pdftitle={
		Dual Cascade Flux Laws
		for the Stochastic Charney--Hasegawa--Mima Equation},
	pdfauthor={},
	pdfsubject={
		Statistically stationary martingale solutions,
		KHM relations, dual cascade}}
\begin{document}
\author{Dingchao Jiao}
	\address{College of Mathematics and Statistics, Chongqing University,
		Chongqing, 401331, China.}
	\email{202606103048S@stu.cqu.edu.cn}
	\author{Huaqiao Wang}
	\address{College of Mathematics and Statistics, Chongqing University,
		Chongqing, 401331, China.}
	\email{wanghuaqiao@cqu.edu.cn}
\thanks{Corresponding author: wanghuaqiao@cqu.edu.cn}
\begin{abstract}
We study dual-cascade flux laws for the stochastic Charney--Hasegawa--Mima equation
on periodic domains with a fixed deformation wavenumber.
Under a weak anomalous dissipation assumption, we rigorously establish
averaged third-order flux laws for families of stationary martingale solutions,
uniformly over the two inertial ranges as the dissipation parameters vanish.
For the direct cascade,  we rigorously derive a potential-vorticity--velocity
Yaglom-type law, a third-order velocity flux law, and the longitudinal $1/8$ law.
For the inverse cascade, we derive a third-order velocity flux law
and the longitudinal $3/2$ law. In particular, the coefficients in these laws depend only on the corresponding injection rates; they
are independent of the deformation wavenumber,
and coincide with those for the two-dimensional Navier--Stokes equations.
We establish these flux laws for spatially and directionally
averaged structure functions without any assumption of statistical isotropy.
Finally, we show that suitable uniform Besov bounds on the physical vorticity rule out the nonzero dual-cascade laws.
\end{abstract}
	
\maketitle
	
\setcounter{tocdepth}{1}
\tableofcontents

\section{Introduction}\label{sec:intro}

Two-dimensional models are widely used to study quasi-geostrophic flows
in planetary atmospheres and drift-wave turbulence in magnetically confined
plasmas. Accordingly, the Charney--Hasegawa--Mima (CHM) equation provides a basic
mathematical model for turbulent dynamics in both settings (see
\cite{Charney1971,HasegawaMima1977,HasegawaMima1978}).
We consider the CHM equation driven by additive stochastic
forcing and subject to viscous dissipation and large-scale damping on the periodic domain
$\T_\lambda^2=\R^2/(\lambda\Z)^2$ with size $\lambda>0$:
\begin{equation}\label{eq:model}
	\partial_tq+u\cdot\nabla q
	=\nu\Delta q-\alpha\Lambda^{-2\gamma}q
	+\partial_tW^\lambda,
\quad u=\nabla^\perp(\kappa^2-\Delta)^{-1}q, \quad q|_{t=0}=q_0.
\end{equation}
Here, $q$ is the potential vorticity,
$u=(u^1,u^2)=\nabla^\perp\psi$ is the velocity field,
and $\psi$ is the stream function satisfying
$q=(\kappa^2-\Delta)\psi$.
We use the conventions $\nabla^\perp=(-\partial_2,\partial_1)$
and $\Lambda=(-\Delta)^{1/2}$.
The parameter $\nu>0$ is the viscosity coefficient,
while $\alpha>0$ controls the strength of the generalized linear
Ekman-type damping associated with the operator
$\Lambda^{-2\gamma}$, where $\gamma\ge0$.
The fixed parameter $\kappa>0$ is the deformation wavenumber,
with corresponding deformation length $\kappa^{-1}$.
When $\kappa=0$, equation \eqref{eq:model} reduces to the two-dimensional Navier--Stokes equations.
We assume that the stochastic forcing takes the following form:
\[
 W^\lambda(t,x)=\sum_{j\ge1}g_j^\lambda(x)W_j(t),
\]
where  $\{g_j^\lambda\}_{j\ge1}$ are smooth, real-valued periodic
scalar functions with zero spatial mean, and $\{W_j\}_{j\ge1}$
is a family of independent standard one-dimensional Wiener processes
defined on a common filtered probability space.
The corresponding unforced, nondissipative CHM equation has two positive-definite quadratic invariants:
\begin{align*}
 E(q)=\frac12\fint_{\T_\lambda^2}
 \bigl(|\nabla\psi|^2+\kappa^2|\psi|^2\bigr)\,dx,\quad
 Z(q)=\frac12\fint_{\T_\lambda^2}
 \bigl(|\Delta\psi|^2+\kappa^2|\nabla\psi|^2\bigr)\,dx,
\end{align*}
where $E$ is the total energy and $Z$ is the total enstrophy.
Both invariants contain kinetic and potential contributions,
given by the first and second terms, respectively.
As $\kappa\to0$, the potential contributions vanish,
and $E$ and $Z$ reduce to the kinetic energy and enstrophy
of the two-dimensional Navier--Stokes equations.
Let $A_\kappa=\kappa^2-\Delta$ and introduce the weighted velocity
\[
w=R^\perp A_\kappa^{-1/2}q,
\quad R^\perp=\nabla^\perp\Lambda^{-1}.
\]
Since $R^\perp$ preserves the $L^2$ norm of mean-zero scalar functions,
the total energy and total enstrophy can be written as
\[
E(q)=\frac12\|w\|_\lambda^2,
\quad Z(q)=\frac12\|\nabla w\|_\lambda^2.
\]
More generally, in Fourier variables, for every $s\in\R$ for which both sides are finite, and we have
\begin{equation}\label{eq:Fourier qw}
	\|\Lambda^sq\|_\lambda^2
	=\|\Lambda^{s+1}w\|_\lambda^2
	+\kappa^2\|\Lambda^sw\|_\lambda^2.
\end{equation}
Taking $s=0$, this identity reads
\begin{equation}\label{eq:q-w-identity}
H(q)=Z(q)+\kappa^2E(q),
\end{equation}
where $H(q)=\frac12\|q\|_\lambda^2.$
Set $K_\kappa=\Lambda A_\kappa^{-1/2}$, so that $u=K_\kappa w$.
Since $q=\kappa^2\psi-\curl u$ and $u\cdot\nabla\psi=0$,
we have
$u\cdot\nabla q=-\curl\bigl((u\cdot\nabla)u\bigr)$.
By the Helmholtz--Leray decomposition of the mean-zero field
$(u\cdot\nabla)u$,
\[
R^\perp A_\kappa^{-1/2}(u\cdot\nabla q)
=-K_\kappa\nabla^\perp\Lambda^{-2}\curl\bigl((u\cdot\nabla)u\bigr)
=K_\kappa\bigl((u\cdot\nabla)u+\nabla p\bigr).
\]
Thus \eqref{eq:model} takes the equivalent form
\begin{equation}\label{eq:CHM-w}
	\begin{cases}
		\partial_t w
		+K_\kappa\bigl((u\cdot\nabla)u+\nabla p\bigr)
		=\nu\Delta w-\alpha\Lambda^{-2\gamma}w
		+\displaystyle\sum_{j\ge1}r_j^\lambda\,\partial_tW_j(t),\\[1mm]
		\nabla\cdot u=0.
	\end{cases}
\end{equation}
Here $p$ is the pressure, normalized to have zero spatial mean, and
$r_j^\lambda=R^\perp A_\kappa^{-1/2}g_j^\lambda$
are divergence-free vector-valued functions.
We define the mean inputs of total energy and total enstrophy
per unit time and unit area, respectively, by
\begin{align}
	\varepsilon=\frac12\sum_{j\ge1}\|r_j^\lambda\|_\lambda^2<\infty,\quad
	\eta=\frac12\sum_{j\ge1}\|\nabla r_j^\lambda\|_\lambda^2<\infty.
	\label{eq:input-enstrophy}
\end{align}
Throughout, $\varepsilon$ and $\eta$ are assumed to be independent of $\lambda$.
By \eqref{eq:q-w-identity}, the mean input rate associated with
$H(q)$ is
\[
\frac12\sum_{j\ge1}\|g_j^\lambda\|_\lambda^2
=\eta+\kappa^2\varepsilon.
\]

For stationary martingale solutions of \eqref{eq:model}
(see Section \ref{subsec:stationary} for the definition and existence),
applying It\^o's formula to $E(q)$ and $H(q)$,
taking expectations, and using stationarity, we obtain the stationary total energy balance:
\begin{align}
	\nu\E\|\nabla w\|_\lambda^2
	+\alpha\E\|\Lambda^{-\gamma}w\|_\lambda^2&=\varepsilon,
	\label{eq:balance-E-intro}
\end{align}
and the stationary balance:
\begin{align}
	\nu\E\|\nabla q\|_\lambda^2
	+\alpha\E\|\Lambda^{-\gamma}q\|_\lambda^2&=\eta+\kappa^2\varepsilon.
	\label{eq:balance-q}
\end{align}
Finally, subtracting $\kappa^2$ times \eqref{eq:balance-E-intro} from \eqref{eq:balance-q} and using \eqref{eq:q-w-identity} leads to the stationary total enstrophy balance:
\begin{align}
	\nu\E\|\Delta w\|_\lambda^2
	+\alpha\E\|\Lambda^{1-\gamma}w\|_\lambda^2&=\eta.
	\label{eq:balance-Z-intro}
\end{align}

\subsection{Dual cascades in CHM turbulence}\label{subsec:physics}

In the classical theory of two-dimensional turbulence, energy and
enstrophy injected at the same scale are transferred towards opposite
ends of the spectrum as demonstrated in
\cite{Kraichnan1967,KraichnanMontgomery1980,BoffettaEcke2012}.
Energy passes from the input scale $\ell_f$ to larger scales,
where it is removed by friction, while enstrophy passes to smaller
scales and is dissipated by viscosity.
Let $\ell_\alpha$ and $\ell_\nu$ denote the friction and viscous
scales, respectively. These transfers take place over the inertial
ranges $\ell_f\ll\ell\ll\ell_\alpha$ and
$\ell_\nu\ll\ell\ll\ell_f$ (see \cite{Eyink1996,BCPSW2020}).
Experiments and numerical simulations have provided substantial
support for both cascades and their statistical predictions in
\cite{ParetTabeling1997,Rutgers1998,Boffetta2007,BoffettaMusacchio2010}.

The CHM equation describes quasi-geostrophic flows in geophysical
fluid dynamics and electrostatic turbulence in magnetized plasmas; for example, see
\cite{Charney1971,HasegawaMima1977,HasegawaMima1978}.
In the geophysical setting, $\psi$ is the stream function of the
horizontal flow, while in the plasma setting, it represents
a normalized electrostatic potential in
\cite{TranBowman2003,TranJhangKimKim2017}.
The deformation length $\kappa^{-1}$ corresponds to the Rossby
deformation radius in the geophysical setting and to an effective
ion Larmor radius in the plasma setting.
For $|k|\gg\kappa$, the kinetic contributions to $E$ and $Z$
dominate, whereas for $|k|\ll\kappa$, the potential contributions
dominate as shown in \cite{BoffettaDeLilloMusacchio2002}.

The dual-cascade picture for CHM turbulence concerns the inverse
transfer of total energy $E$ and the direct transfer of total
enstrophy $Z$.
When the inverse cascade reaches $|k|\ll\kappa$, energy is
transferred into a range in which potential energy dominates, as shown in
\cite{TranBowman2003}.
Theoretical estimates and numerical studies \cite{TranDritschel2006,Watanabe1997} show that energy transfer
to larger scales can be strongly impeded in this regime.
Dissipation can also influence inertial-range statistics,
as studied in two-dimensional Navier--Stokes turbulence
with finite friction \cite{Bernard2000} and in simulations of
a forced and damped CHM model with a background density gradient
\cite{TranJhangKimKim2017}.
Further physical and numerical studies of the CHM equation can be
found in
\cite{OttavianiKrommes1992,SpineanuVlad2005,NazarenkoQuinn2009,BurgessDritschel2022}.

Third-order scaling laws describe the dual cascade quantitatively
by relating the statistics of field increments to the mean fluxes
of energy and enstrophy in the two inertial ranges.
For the inverse energy cascade in CHM turbulence,
Boffetta, De Lillo, and Musacchio \cite{BoffettaDeLilloMusacchio2002}
formally derived the longitudinal $3/2$ law and found numerical
support for it in simulations of the long-wavelength limit.
Although the CHM total energy $E$ includes a potential-energy
contribution, the coefficient in this law is independent of the
deformation wavenumber $\kappa$ and agrees with that for
two-dimensional Navier--Stokes turbulence.

For comparison, Kolmogorov's theory describes a direct energy
cascade towards small scales in three-dimensional turbulence
\cite{Kolmogorov1941Local,Kolmogorov1941Decay,Kolmogorov1941Dissipation}.
Under the assumptions of spatial homogeneity, isotropy,
and statistical stationarity, the corresponding longitudinal
third-order relation is the celebrated $4/5$ law:
\[
\E\left(\delta_hu\cdot\frac h{|h|}\right)^3
\sim-\frac45\varepsilon|h|,
\quad \ell_\nu\ll|h|\ll\ell_f,
\]
where $\delta_hu(x)=u(x+h)-u(x)$ is the velocity increment,
$\varepsilon$ is the mean energy input rate.
Returning to the CHM equation, the longitudinal relation for the inverse energy
cascade reads
\begin{equation}\label{eq:formal-inverse-long}
	\E\left(\delta_hu\cdot\frac h{|h|}\right)^3
	\sim\frac32\varepsilon|h|,
	\quad \ell_f\ll|h|\ll\ell_\alpha.
\end{equation}
In the long-wavelength limit, the gyrokinetic inverse-flux law
reduces to the CHM third-order energy-flux relation underlying
\eqref{eq:formal-inverse-long} (see
\cite{PlunkCowleySchekochihinTatsuno2010}).
For the direct transfer of total enstrophy, we consider the
longitudinal relation:
\begin{equation}\label{eq:formal-direct-long}
	\E\left(\delta_hu\cdot\frac h{|h|}\right)^3
	\sim\frac18\eta|h|^3,
	\quad \ell_\nu\ll|h|\ll\ell_f,
\end{equation}
together with the mixed velocity--potential-vorticity relation:
\begin{equation}\label{eq:formal-direct-q}
	\E\left(|\delta_hq|^2\delta_hu\cdot\frac h{|h|}\right)
	\sim-2\eta|h|,
	\quad \ell_\nu\ll|h|\ll\ell_f.
\end{equation}
Derivations and discussions of the corresponding relations for the
two-dimensional Navier--Stokes equations can be found in
\cite{Bernard1999,Lindborg1999,Yakhot1999,XieBuhler2018}.

The same cascade theory also predicts kinetic-energy spectra.
Strong-turbulence dimensional arguments show a $|k|^{-5/3}$ spectrum
for the inverse energy cascade and a $|k|^{-3}$ spectrum for the
direct enstrophy cascade.
Each exponent is obtained when the corresponding cascade range
lies in either asymptotic regime, $|k|\ll\kappa$ or $|k|\gg\kappa$ as shown in
\cite{OttavianiKrommes1992,BoffettaDeLilloMusacchio2002}.
With $k_f=\ell_f^{-1}$ denoting the forcing wavenumber, the predicted
kinetic-energy spectra in the inverse and direct cascade ranges
are, respectively,
\begin{subequations}\label{eq:formal-kinetic-spectra}
	\begin{align}
		|k|\E|\widehat u(k)|^2&\sim\varepsilon^{2/3}|k|^{-5/3},
		\ \ \ell_\alpha^{-1}\ll|k|\ll\ell_f^{-1},\label{eq:formal-inverse-spectrum}\\
		|k|\E|\widehat u(k)|^2&\sim\eta^{2/3}|k|^{-3},
		\ \ \ell_f^{-1}\ll|k|\ll\ell_\nu^{-1}.\label{eq:formal-direct-spectrum}
	\end{align}
\end{subequations}
The inverse-cascade spectral prefactor may depend on $\kappa$,
even though the coefficient in \eqref{eq:formal-inverse-long} does not.

These physical and numerical findings motivate a rigorous study
of flux relations for the CHM equation.
A natural question is whether, at a fixed deformation length,
the third-order laws for both CHM cascades retain the coefficients
of their two-dimensional Navier--Stokes counterparts.
We first review the rigorous results for related equations
and then state our main results.

\subsection{Rigorous flux laws and the CHM problem}\label{subsec:wad}

The dual cascade and third-order statistical relations described above
are supported by theoretical, experimental, and numerical studies.
However, deriving these relations rigorously from the fluid equations
remains a challenging problem in the mathematical theory of turbulence.
Studies of local energy balances and defects in energy conservation
have revealed the connection between nonlinear energy transfer
and third-order statistics of velocity increments (see
\cite{ConstantinETiti1994,DuchonRobert2000,Eyink2003,Novack2024}).
Bedrossian, Coti Zelati, Punshon-Smith, and Weber\cite{BCPSW2019} proved the spherically averaged $4/5$ law for the three-dimensional stochastic
	Navier--Stokes equations under weak anomalous dissipation. This condition is weaker than a bound on
	the mean kinetic energy that is uniform in viscosity. They later established the two-dimensional
	dual-cascade flux laws under analogous conditions on energy and
	enstrophy dissipation in\cite{BCPSW2020}.
The resulting flux laws involve spatial and angular averages
and require neither statistical isotropy nor a prescribed scaling
of the energy spectrum.
Moreover, necessary and sufficient conditions for the corresponding
flux laws have been formulated in terms of high-frequency dissipation
and low-frequency energy transfer in \cite{Dudley2024}. In \cite{Papathanasiou2021},
this line of research was extended from periodic domains
to bounded domains, yielding local third-order laws;
for deterministic versions of these laws for the Euler
and Navier--Stokes equations, see
\cite{HofmanovaPappaletteraZhuZhu2025,Novack2024} and their references.

These studies have also motivated rigorous analyses of third-order
relations in other models of turbulence.
For results on cascade fluxes in the $\beta$--plane turbulence with Coriolis force and the stochastic
surface quasi-geostrophic (SQG) equation, as well as counterparts
of Kolmogorov's law for the one-dimensional stochastic Burgers equation,
see
\cite{CacchioHannaniStaffilaniCoriolis2026,
	CacchioHannaniStaffilaniBeta2026,LiuLuWang2026,GaoKuksin2023}.
These developments show that the rigorous study of classical flux laws
can be extended to equations with different dynamical structures;
the conserved quantities, third-order statistics, and conditions
under which the laws hold must nevertheless be determined
for each equation.

For the CHM equation, the presence of a fixed deformation scale
modifies the form of the conserved quantities.
Consequently, the results of Navier--Stokes equations do not directly yield
rigorous proofs of the CHM third-order relations discussed above.
Meanwhile, the solution theory for the CHM equation has been established
in both deterministic and stochastic settings, addressing
well-posedness, martingale solutions, and invariant measures; for example, see
\cite{GuoHan2004,KarakazianNassif,FlandoliTahraoui2027,
	ButoriFlandoliTahraoui2026,GuoLiHan2018,ButoriCampolinaFlandoli2026}.

Inspired by \cite{BCPSW2019,BCPSW2020}, the main aim of this paper is to provide sufficient conditions
for averaged third-order flux laws for the CHM dual cascade
with a fixed deformation scale.
Specifically, we rigorously establish direct and inverse cascade
flux laws for stationary martingale solutions to the CHM equation
under weak anomalous dissipation and suitable assumptions on the forcing.
In Theorems \ref{thm:direct} and \ref{thm:inverse}, we state the direct and inverse flux laws, respectively. In Theorems \ref{thm:direct-besov-obstruction}
and \ref{thm:inverse-besov-obstruction}, we identify obstructions
to nonzero flux laws in the direct and inverse cascades.
Under the stated uniform Besov bounds on the physical vorticity,
the corresponding normalized third-order fluxes vanish at small
and large scales, respectively.

\subsection{Main results and the proof strategy}\label{subsec:main-results}

The dual-cascade theory discussed above predicts that, in the limit
of separation between the injection and dissipation scales,
the input into $E$ is removed by large-scale damping,
whereas the input into $Z$ is dissipated by viscosity at small scales.
By the stationary balances \eqref{eq:balance-E-intro} and
\eqref{eq:balance-Z-intro}, this behavior can be expressed
by the vanishing of the viscous dissipation of $E$
and the damping dissipation of $Z$, respectively.
Motivated by this physical expectation and the related work
in \cite{BCPSW2020}, we fix $\kappa>0$ and $\gamma\ge0$
and introduce the following weak anomalous dissipation condition
for families of stationary martingale solutions to the CHM equation.

\begin{definition}[Weak anomalous dissipation]\label{def:wad}
	Let $\{q\}_{\nu,\alpha\in(0,1)}$ be a family of stationary
	martingale solutions, and set $w=R^\perp A_\kappa^{-1/2}q$.
	We say that this family satisfies weak anomalous dissipation if
	\begin{subequations}\label{eq:wad}
		\begin{align}
			\lim_{\nu\to0}\sup_{\alpha\in(0,1)}
			\nu\E\norm{\nabla w}_\lambda^2&=0,
			\label{eq:wad-E}\\
			\lim_{\alpha\to0}\sup_{\nu\in(0,1)}
			\alpha\E\norm{\Lambda^{1-\gamma}w}_\lambda^2&=0.
			\label{eq:wad-Z}
		\end{align}
	\end{subequations}
\end{definition}

\begin{remark}\label{rem:wad-balance}
	By the stationary balances \eqref{eq:balance-E-intro} and
	\eqref{eq:balance-Z-intro}, the condition in Definition
	\ref{def:wad} is equivalent to
	\begin{align*}
		\lim_{\nu\to0}\sup_{\alpha\in(0,1)}
		\left|
		\alpha\E\|\Lambda^{-\gamma}w\|_\lambda^2-\varepsilon
		\right|=0,\quad
		\lim_{\alpha\to0}\sup_{\nu\in(0,1)}
		\left|
		\nu\E\|\Delta w\|_\lambda^2-\eta
		\right|=0.
	\end{align*}
\end{remark}

\begin{remark}
	\label{rem:wad-comparable-parameters}
	If the parameters are restricted to $\nu\sim\alpha$,
	the two weak anomalous dissipation conditions in
	Definition \ref{def:wad} are equivalent.
	Indeed, for every $\gamma\ge0$, the interpolation and the stationary balances
	\eqref{eq:balance-E-intro} and
	\eqref{eq:balance-Z-intro} imply
	\begin{align*}
		\alpha\E\|\Lambda^{1-\gamma}w\|_\lambda^2
		\lesssim
		\left(\nu\E\|\nabla w\|_\lambda^2\right)^{1/(\gamma+1)}
		\left(\alpha\E\|\Lambda^{-\gamma}w\|_\lambda^2\right)^{\gamma/(\gamma+1)}
		\lesssim
		\varepsilon^{\gamma/(\gamma+1)}
		\left(\nu\E\|\nabla w\|_\lambda^2\right)^{1/(\gamma+1)},
	\end{align*}
	and
	\begin{align*}
		\nu\E\|\nabla w\|_\lambda^2
		\lesssim
		\left(\alpha\E\|\Lambda^{1-\gamma}w\|_\lambda^2\right)^{1/(\gamma+1)}
		\left(\nu\E\|\Delta w\|_\lambda^2\right)^{\gamma/(\gamma+1)}
		\lesssim
		\eta^{\gamma/(\gamma+1)}
		\left(\alpha\E\|\Lambda^{1-\gamma}w\|_\lambda^2\right)^{1/(\gamma+1)}.
	\end{align*}
	Thus, as $\nu,\alpha\to0$ with $\nu\sim\alpha$,
	the vanishing of the dissipation term in \eqref{eq:wad-E}
	is equivalent to that of the term in \eqref{eq:wad-Z}.
	
	This restriction is particularly relevant
	in the case of linear damping ($\gamma=0$),
	as it excludes the regime in which $\nu\to0$
	while $\alpha$ remains fixed. As in \cite{BCPSW2020},
	Theorems \ref{thm:direct}, \ref{thm:inverse}
	and \ref{thm:large-scale-combined-flux}
	remain valid under this relaxed condition,
	provided that the supremums over the dissipation
	parameters in \eqref{eq:direct-scale} and
	\eqref{eq:inverse-scale}, as well as the joint
	limits in the flux laws, are restricted to
	$\nu\sim\alpha$.
\end{remark}

\begin{remark}\label{rem:wad-existence}
The weak anomalous dissipation condition \eqref{eq:wad} imposes
an additional requirement on the family of stationary martingale
solutions as the dissipation parameters tend to zero, beyond what
is ensured by existence at fixed parameters.
Similar assumptions have been used to establish the spherically
averaged $4/5$ law and the dual-cascade flux laws for the stochastic
Navier--Stokes equations in three and two dimensions, respectively,
as well as mixed third-order flux laws for the SQG equation; see
\cite{BCPSW2019,BCPSW2020,LiuLuWang2026}.
Constructing families of stationary martingale solutions to the
CHM equation satisfying \eqref{eq:wad} remains a subject for further
investigation.
\end{remark}

In addition to weak anomalous dissipation,
the flux laws involve the distribution of the forcing across scales.
Since the domain size varies with the parameters,
we require uniform control of forcing correlations
under small-scale expansion and large-scale averaging.
To this end, we impose the following assumptions on the forcing.

\begin{assumption}\label{ass:noise}
	For $\lambda\ge1$, the rates
	$\varepsilon,\eta\in(0,\infty)$ defined in
	\eqref{eq:input-enstrophy}
	are independent of $\lambda$.
	Moreover, assume that
	\begin{equation}\label{eq:noise-high}
		\sup_{\lambda\ge1}\sum_{j\ge1}
		\norm{\Lambda^3r_j^\lambda}_\lambda^2<\infty,
	\end{equation}
	and
	\begin{equation}\label{eq:noise-low}
		\lim_{\delta\to0}\sup_{\lambda\ge1}
		\sum_{j\ge1}\norm{(r_j^\lambda)_\delta}_\lambda^2=0,
	\end{equation}
	where $f_\delta$ denotes the part of $f$
	supported on frequencies $|k|\le\delta$.
\end{assumption}

Condition \eqref{eq:noise-high} controls the high-frequency part
of the forcing uniformly in $\lambda$,
while \eqref{eq:noise-low} rules out concentration of
the energy input near zero frequency.
These conditions can be interpreted as requiring that
the inputs into $E$ and $Z$ occur predominantly at
$O(1)$ spatial scales that remain unchanged as
the periodic domain expands.
This control ensures that the forcing correlation functions
have the required convergence properties
as $\nu\to0$ and $\alpha\to0$.

We now state our main results on the dual cascade
for the CHM equation.
We begin with the third-order laws for the direct cascade.

\begin{theorem}[Direct cascade]\label{thm:direct}
	Let $1\le\lambda=\lambda(\alpha)<\infty$ be a continuous,
	monotonically decreasing function such that
	$\lambda(\alpha)\to\infty$ as $\alpha\to0$.
	Suppose that Assumption \ref{ass:noise} holds,
	and let $\{q\}_{\nu,\alpha\in(0,1)}$ be a family
	of stationary martingale solutions satisfying
	Definition \ref{def:wad}.
	Then there exists $\ell_\nu\in(0,1)$,
	with $\ell_\nu\to0$ as $\nu\to0$, such that
	\begin{subequations}\label{eq:direct-laws}
		\begin{align}
			\lim_{\ell_I\to0}\limsup_{\nu,\alpha\to0}
			\sup_{\ell\in[\ell_\nu,\ell_I]}
			\left|\frac1\ell\E\fint_{\mathbb S^1}\fint_{\T_\lambda^2}
			|\delta_{\ell n}q|^2\delta_{\ell n}u\cdot n\,dx\,dn+2\eta\right|&=0,
			\label{eq:direct-q}\\
			\lim_{\ell_I\to0}\limsup_{\nu,\alpha\to0}
			\sup_{\ell\in[\ell_\nu,\ell_I]}
			\left|\frac1{\ell^3}\E\fint_{\mathbb S^1}\fint_{\T_\lambda^2}
			|\delta_{\ell n}u|^2\delta_{\ell n}u\cdot n\,dx\,dn-\frac\eta4\right|&=0,
			\label{eq:direct-u}\\
			\lim_{\ell_I\to0}\limsup_{\nu,\alpha\to0}
			\sup_{\ell\in[\ell_\nu,\ell_I]}
			\left|\frac1{\ell^3}\E\fint_{\mathbb S^1}\fint_{\T_\lambda^2}
			(\delta_{\ell n}u\cdot n)^3\,dx\,dn-\frac\eta8\right|&=0.
			\label{eq:direct-long}
		\end{align}
	\end{subequations}
\end{theorem}

Under the same assumptions, the inverse flux laws hold in the large-scale inertial range.

\begin{theorem}[Inverse cascade]\label{thm:inverse}
	Under the assumptions of Theorem \ref{thm:direct},
	there exists $\ell_\alpha>1$,
	with $\ell_\alpha\to\infty$ and
	$\ell_\alpha/\lambda(\alpha)\to0$ as $\alpha\to0$,
	such that
	\begin{subequations}\label{eq:inverse-laws}
		\begin{align}
			\lim_{\ell_I\to\infty}\limsup_{\nu,\alpha\to0}
			\sup_{\ell\in[\ell_I,\ell_\alpha]}
			\left|\frac1\ell\E\fint_{\mathbb S^1}\fint_{\T_\lambda^2}
			|\delta_{\ell n}u|^2\delta_{\ell n}u\cdot n\,dx\,dn-2\varepsilon\right|&=0,
			\label{eq:inverse-u}\\
			\lim_{\ell_I\to\infty}\limsup_{\nu,\alpha\to0}
			\sup_{\ell\in[\ell_I,\ell_\alpha]}
			\left|\frac1\ell\E\fint_{\mathbb S^1}\fint_{\T_\lambda^2}
			(\delta_{\ell n}u\cdot n)^3\,dx\,dn-\frac{3\varepsilon}2\right|&=0.
			\label{eq:inverse-long}
		\end{align}
	\end{subequations}
\end{theorem}

The third-order laws in both theorems hold uniformly
throughout their respective inertial ranges.
We use spatial and directional averages,
without assuming statistical isotropy of
the solutions or the forcing.

\begin{remark}\label{rem:scales}
	The scales $\ell_\nu\to0$ and $\ell_\alpha\to\infty$
	in the theorems can be chosen so that
	\begin{equation}\label{eq:direct-scale}
		\lim_{\nu\to0}
		\ell_\nu^{-2}\left(\sup_{\alpha\in(0,1)}
		\nu\E\norm{\nabla w}_\lambda^2\right)=0,
	\end{equation}
	and
	\begin{equation}\label{eq:inverse-scale}
		\lim_{\alpha\to0}\ell_\alpha^2
		\left(\sup_{\nu\in(0,1)}
		\alpha\E\norm{\Lambda^{1-\gamma}w}_\lambda^2\right)=0.
	\end{equation}
	Weak anomalous dissipation guarantees such a choice.
	Since $\lambda(\alpha)\to\infty$ as $\alpha\to0$,
	we can further require that
	$\ell_\alpha/\lambda(\alpha)\to0$.
	Moreover, the uniformity of each limit in the weak anomalous
	dissipation condition with respect to the other parameter
	ensures that the order in which $\nu$ and $\alpha$
	tend to zero does not affect the above limits.
\end{remark}

Although the fixed deformation wavenumber $\kappa$ changes the composition
of the conserved quantities, under our assumptions the coefficients
in the third-order laws above coincide with those for the two-dimensional
Navier--Stokes equations and are independent of $\kappa$.
The direct cascade law above describes the small-scale behavior
of the mixed potential-vorticity--velocity structure function.
In the inverse inertial range, however,
its linear coefficient depends on $\kappa$,
while its difference from $\kappa^2$ times the velocity flux
structure function tends to zero.
The following theorem gives a rigorous formulation of these scaling behaviors.

\begin{theorem}
	\label{thm:large-scale-combined-flux}
	Under the assumptions of Theorem \ref{thm:direct},
	there exists $\ell_\alpha>1$,
	with $\ell_\alpha\to\infty$ and
	$\ell_\alpha/\lambda(\alpha)\to0$ as $\alpha\to0$,
	such that
	\begin{subequations}\label{eq:large-scale-q-laws}
		\begin{align}
			\lim_{\ell_I\to\infty}
			\limsup_{\nu,\alpha\to0}
			\sup_{\ell\in[\ell_I,\ell_\alpha]}
			\left|
			\E\fint_{\mathbb S^1}\fint_{\T_\lambda^2}
			\left(
			|\delta_{\ell n}q|^2
			-\kappa^2|\delta_{\ell n}u|^2
			\right)
			(\delta_{\ell n}u\cdot n)\,dx\,dn
			\right|&=0,
			\label{eq:large-scale-combined-flux}\\
			\lim_{\ell_I\to\infty}
			\limsup_{\nu,\alpha\to0}
			\sup_{\ell\in[\ell_I,\ell_\alpha]}
			\left|
			\frac1\ell
			\E\fint_{\mathbb S^1}\fint_{\T_\lambda^2}
			|\delta_{\ell n}q|^2
			\delta_{\ell n}u\cdot n\,dx\,dn
			-2\kappa^2\varepsilon
			\right|&=0.	\label{eq:inverse-q}
		\end{align}
	\end{subequations}
\end{theorem}
\noindent In particular, it suffices to choose $\ell_\alpha \to \infty$ satisfying \eqref{eq:inverse-scale}.

\begin{remark}
	Let $\omega=\operatorname{curl}u=\Delta\psi$
	denote the physical vorticity, then the following identity holds:
	\[
	\begin{aligned}
		\E\fint_{\mathbb S^1}\fint_{\T_\lambda^2}
		\left(
		|\delta_{\ell n}q|^2-\kappa^2|\delta_{\ell n}u|^2
		\right)
		(\delta_{\ell n}u\cdot n)\,dx\,dn
		=
		\E\fint_{\mathbb S^1}\fint_{\T_\lambda^2}
		|\delta_{\ell n}\omega|^2
		(\delta_{\ell n}u\cdot n)\,dx\,dn.
	\end{aligned}
	\]
	Thus, the structure function appearing in
	\eqref{eq:large-scale-combined-flux}
	is precisely the third-order mixed structure function
	of the physical vorticity and velocity.
	Hence, \eqref{eq:large-scale-combined-flux}
	establishes its uniform vanishing in the inverse-cascade
	inertial range.
	
\end{remark}

We next present two obstructions to the nonzero flux laws in
Theorems \ref{thm:direct} and \ref{thm:inverse}.
We show that a suitable uniform Besov bound on the physical vorticity
forces the corresponding normalized structure functions to vanish
in the relevant scale limit.

\begin{theorem}
	\label{thm:direct-besov-obstruction}
	Fix $\kappa>0$ and $\gamma\ge0$.
	Let $\{q\}_{\nu,\alpha\in(0,1)}$
	be a family of stationary martingale solutions
	to equation \eqref{eq:model}.
	Assume that for some $s\in(0,1)$, the physical vorticity
	$\omega=\operatorname{curl}u=-\Lambda^2A_\kappa^{-1}q$
	satisfies
	\begin{equation}\label{eq:direct-besov-ass}
		\sup_{\nu,\alpha\in(0,1)}
		\E\|\omega\|_{B^s_{3,\infty}(\T_\lambda^2)}^3
		<\infty.
	\end{equation}
	Then  the direct-cascade flux laws
	\eqref{eq:direct-q}, \eqref{eq:direct-u} and \eqref{eq:direct-long}
	cannot hold. Specifically,
	\begin{subequations}\label{eq:direct-besov-vanishing}
		\begin{align}
			\lim_{\ell\to0}
			\sup_{\nu,\alpha\in(0,1)}
			\left|
			\frac1\ell
			\E\fint_{\mathbb S^1}\fint_{\T_\lambda^2}
			|\delta_{\ell n}q|^2
			\delta_{\ell n}u\cdot n\,dx\,dn
			\right|
			&=0,
			\label{eq:direct-besov-q}\\
			\lim_{\ell\to0}
			\sup_{\nu,\alpha\in(0,1)}
			\left|
			\frac1{\ell^3}
			\E\fint_{\mathbb S^1}\fint_{\T_\lambda^2}
			|\delta_{\ell n}u|^2
			\delta_{\ell n}u\cdot n\,dx\,dn
			\right|
			&=0,
			\label{eq:direct-besov-u}\\
			\lim_{\ell\to0}
			\sup_{\nu,\alpha\in(0,1)}
			\left|
			\frac1{\ell^3}
			\E\fint_{\mathbb S^1}\fint_{\T_\lambda^2}
			(\delta_{\ell n}u\cdot n)^3\,dx\,dn
			\right|
			&=0.
			\label{eq:direct-besov-longitudinal}
		\end{align}
	\end{subequations}
\end{theorem}

For the inverse cascade, we study the large-scale limits of the two normalized velocity structure functions under a uniform homogeneous Besov bound on the physical vorticity.

\begin{theorem}
	\label{thm:inverse-besov-obstruction}
	Fix $\kappa>0$ and $\gamma\ge0$.
	Let $\{q\}_{\nu,\alpha\in(0,1)}$
	be a family of stationary martingale solutions
	to equation \eqref{eq:model}.
	Assume that for some $s\in(0,1/3)$, the physical vorticity
	$\omega=\operatorname{curl}u=-\Lambda^2A_\kappa^{-1}q$
	satisfies
	\begin{equation}\label{eq:inverse-besov-ass}
		\sup_{\nu,\alpha\in(0,1)}
		\E\|\omega\|_{\dot B^{s-1}_{3,\infty}(\T_\lambda^2)}^3
		<\infty.
	\end{equation}
	Then the inverse-cascade flux laws
	\eqref{eq:inverse-u} and \eqref{eq:inverse-long}
	cannot hold. Specifically,
	\begin{subequations}\label{eq:inverse-besov-vanishing}
		\begin{align}
			\lim_{\ell\to\infty}
			\sup_{\nu,\alpha\in(0,1)}
			\left|
			\frac1\ell
			\E\fint_{\mathbb S^1}\fint_{\T_\lambda^2}
			|\delta_{\ell n}u|^2
			\delta_{\ell n}u\cdot n\,dx\,dn
			\right|
			&=0,
			\label{eq:inverse-besov-u}\\
			\lim_{\ell\to\infty}
			\sup_{\nu,\alpha\in(0,1)}
			\left|
			\frac1\ell
			\E\fint_{\mathbb S^1}\fint_{\T_\lambda^2}
			(\delta_{\ell n}u\cdot n)^3\,dx\,dn
			\right|
			&=0.
			\label{eq:inverse-besov-longitudinal}
		\end{align}
	\end{subequations}
\end{theorem}

\noindent \textbf{Overview of the proof and main ideas.}
Our proofs of the dual-cascade flux laws draw on the framework developed in \cite{BCPSW2019,BCPSW2020},
which uses the K\'arm\'an--Howarth--Monin (KHM) relations
to study third-order flux laws.
By examining the evolution of two-point correlation functions
and using stationarity,
we obtain exact balance relations between the third-order fluxes
and the viscous, damping, and forcing correlation terms.

First, the energy balance and the third-order velocity flux laws involve the same velocity field in the two-dimensional Navier--Stokes equations.
In the CHM equations, however, the energy balance controls the weighted velocity $w$, while
the velocity flux laws involve increments of the physical
velocity $u=K_\kappa w$.
Since $u\cdot\nabla\psi=0$, the Helmholtz--Leray decomposition  leads to the equivalent
equation \eqref{eq:CHM-w}, in which $K_\kappa$ acts on the
divergence-free part of the velocity nonlinearity.
In the spatially averaged two-point equation, we use the
self-adjointness of $K_\kappa$ and its commutation with translations
to move it from the nonlinear term onto the other factor $w$.
Since $K_\kappa w=u$, the resulting tensor KHM relation expresses
the third-order flux in terms of increments of $u$, while retaining
the second-order correlations of $w$.

Second, in the proof of the Yaglom-type law for the two-dimensional Navier--Stokes equations (see \cite[Section~3.1]{BCPSW2020}), weak anomalous dissipation makes the vorticity damping term vanish. In the CHM equations, however, the damping term in the potential-vorticity balance retains a nonzero energy contribution as the dissipation parameters vanish.
Indeed, $H=Z+\kappa^2E$ has an injection rate of
$\eta+\kappa^2\varepsilon$. Applying \eqref{eq:Fourier qw}, the stationary
energy balance, and weak anomalous dissipation, we have
\begin{equation}\label{eq:q-drag-limit-final}
	\alpha\E\|\Lambda^{-\gamma}q\|_\lambda^2
	\to\kappa^2\varepsilon
	\quad\text{as }\nu,\alpha\to0.
\end{equation}
This nonzero limit prevents the damping term from being discarded as $\nu,\alpha\to0$, which makes the analysis more delicate than in the Navier--Stokes equations. To isolate the contribution of $Z$, we first prove the third-order
velocity flux law \eqref{eq:direct-u} by using the stationary energy
balance to cancel the leading forcing and damping terms.
We then subtract $\kappa^2$ times the circle-averaged velocity
flux relation \eqref{eq:trace-radial} from the mixed
potential-vorticity--velocity flux relation \eqref{eq:scalar-radial}.
Applying Lemma~\ref{lem:two-point-fourier} to the differences
of the two-point correlations yields \eqref{eq:1.33a-KHM}, in which
the damping term tends to zero by \eqref{eq:wad-Z}.
The resulting relation determines the small-scale limit of
$(\overline{\mathfrak D}(\ell)-\kappa^2\overline D(\ell))/\ell$.
The correction $\kappa^2\overline D(\ell)/\ell$ tends to zero
by \eqref{eq:direct-u}, giving the Yaglom-type law.
The longitudinal law  then follows from the longitudinal KHM relation
and \eqref{eq:direct-u}.

In the inverse inertial range, the disk average of the forcing correlation
tends to zero. With $\ell_\alpha$ chosen as in Remark~\ref{rem:scales},
the leading contribution to $\overline D(\ell)/\ell$ comes from the
damping correlation of $w$ at zero separation.
The stationary energy balance and weak anomalous dissipation then give
\eqref{eq:inverse-u}. Combining this with the longitudinal KHM relation
yields the $3/2$ law \eqref{eq:inverse-long}.

Finally, for the obstruction results, we estimate the normalized
structure functions  under Besov bounds on the physical
vorticity $\omega$ rather than the potential vorticity $q$.  Since $q=-(I+\kappa^2\Lambda^{-2})\omega$, the same Besov bound on $q$ would impose stronger control at low frequencies.
When $\gamma=0$, the same uniform inhomogeneous Besov bound on $q$ would also force both
dissipation terms in the stationary energy balance to vanish as
$\nu,\alpha\to0$, contradicting the fixed positive energy input.

At small scales, the estimate
$\|\delta_{\ell n}u\|_{L^3_\lambda}
\lesssim \ell\|\omega\|_{L^3_\lambda}$
alone only yields  an $O(1)$ bound  for the two normalized velocity structure functions, which is insufficient to
establish their decay as $\ell\to0$.
The key to overcoming this difficulty is to isolate
the first-order term $\ell(\nabla u(x))n$ in the velocity increment
$\delta_{\ell n}u(x)$.
By incompressibility, $\nabla u(x)$ is a trace-free $2\times2$ matrix,
so both leading cubic terms $|(\nabla u)n|^2((\nabla u)n\cdot n)$ and $((\nabla u)n\cdot n)^3$
have zero average over $ S^1$.
The Besov bound on $\omega$ then controls the remainder, giving
$O(\ell^s)$ decay for both normalized structure functions.
The mixed potential-vorticity--velocity flux involves $q$, but
\eqref{eq:physical-vorticity-flux-identity} decomposes it into two
terms after spatial averaging.
The first is a mixed flux involving the physical vorticity $\omega$
and can be estimated directly using vorticity increments.
The second is controlled by the preceding velocity estimate.
Thus, the  Besov condition on the physical vorticity  rules out
all three nonzero direct-cascade flux laws.
At large scales, a localized multiplier estimate can control
velocity increments via the homogeneous Besov bound on the
physical vorticity.

\subsection{Notation and conventions}\label{subsec:notation}

Throughout this paper, the spatial average is defined by
\[
\fint_{\T_\lambda^2}f(x)\,dx
:=\frac1{\lambda^2}\int_{\T_\lambda^2}f(x)\,dx.
\]
For $1\le p<\infty$, we define the normalized
$L^p$ norm by
\[
\|f\|_{L^p_\lambda}
:=
\left(
\fint_{\T_\lambda^2}|f(x)|^p\,dx
\right)^{1/p}.
\]
In particular, we write
$\|f\|_\lambda:=\|f\|_{L^2_\lambda}$.
For real-valued scalar functions $f,g$,
the corresponding $L^2$ inner product is defined by
\[
(f,g)_\lambda
:=\fint_{\T_\lambda^2}f(x)g(x)\,dx,
\]
and we denote the zero-mean subspace of $L^2(\T_\lambda^2;\R)$ by
\[
L_0^2(\T_\lambda^2)
:=\left\{
f\in L^2(\T_\lambda^2;\R):
\fint_{\T_\lambda^2}f(x)\,dx=0
\right\}.
\]

We write $f\lesssim g$ if there exists $C>0$ such that $f\le Cg$
(and analogously for $f\gtrsim g$).
We write $f\sim g$ if  there exists $C> 0$ such that
$C^{-1}f\le g\le Cf.$
We also use the following notation for translations and increments.
For $y\in\R^2$, we set $(T_yf)(x):=f(x+y)$ and
$\delta_yf(x):=f(x+y)-f(x).$
For $y\ne0$, we write $\widehat y=y/|y|$.
On the unit circle $\mathbb S^1$, $\fint$ denotes the normalized arc length average.

For tensor calculations, we adopt the following conventions.
The tensor product $u\otimes v$ of two vectors has components
$(u\otimes v)_{ij}=u^iv^j$.
For rank-two tensors $A,B$, we use the Frobenius inner product
$A:B=\sum_{i,j}A_{ij}B_{ij}$
and the associated norm $|A|=\sqrt{A:A}.$

We set $\mathbb Z_\lambda^2=(2\pi/\lambda)\mathbb Z^2$
and use the following Fourier conventions:
\[
\widehat f(k)
=\fint_{\T_\lambda^2}f(x)e^{-ik\cdot x}\,dx,
\quad
f(x)
=\sum_{k\in\mathbb Z_\lambda^2}\widehat f(k)e^{ik\cdot x},
\]
with the corresponding Parseval identity
$
\|f\|_\lambda^2
=\sum_{k\in\mathbb Z_\lambda^2}|\widehat f(k)|^2.
$
For $\delta>0$, we define the low-frequency cutoff by
\[
f_\delta(x)
:=\sum_{\substack{k\in\mathbb Z_\lambda^2: |k|\le\delta}}
\widehat f(k)e^{ik\cdot x}.
\]
Fourier multipliers are defined with respect to this frequency lattice.
In particular, for $s\in\R$ and $k\ne0$, $\Lambda^s$ satisfies
$\widehat{\Lambda^sf}(k)=|k|^s\widehat f(k).$
All negative-order Fourier multipliers act on functions with zero spatial mean.

Finally, we define the inhomogeneous and homogeneous Besov norms as below (see \cite[Chapter~2]{BahouriCheminDanchin2011}).
Choose a radial function
$\chi\in C_c^\infty(\R^2)$, independent of $\lambda$,
such that $0\le\chi\le1$ and
\[
\chi(\xi)=
\begin{cases}
	1, & |\xi|\le\frac34,\\
	0, & |\xi|\ge\frac43,
\end{cases}
\quad
\varphi(\xi):=\chi(\xi/2)-\chi(\xi).
\]
Then
$\supp\varphi
\subset
\left\{
\xi\in\R^2:
\frac34\le|\xi|\le\frac83
\right\}.$
The corresponding inhomogeneous and homogeneous partitions of unity are
\[
\chi(\xi)+\sum_{j\ge0}\varphi(2^{-j}\xi)=1,
\quad \xi\in\R^2;\quad
\sum_{j\in\Z}\varphi(2^{-j}\xi)=1,
\quad \,\xi\in\mathbb{R}^2\setminus\{0\}.
\]
Using these cutoffs, we introduce the
Littlewood--Paley decomposition on $\T_\lambda^2$.
The low-frequency block in the inhomogeneous decomposition
and the homogeneous dyadic blocks are defined, respectively, by
\begin{align*}
	\Delta_{-1}f(x):=
	\sum_{k\in\mathbb Z_\lambda^2}
	\chi(k)\widehat f(k)e^{ik\cdot x},\quad
	\dot\Delta_jf(x):=
	\sum_{k\in\mathbb Z_\lambda^2\setminus\{0\}}
	\varphi(2^{-j}k)\widehat f(k)e^{ik\cdot x},
	\quad j\in\Z.
\end{align*}
Accordingly, in the sense of distributions, we have
\[
f=\Delta_{-1}f+\sum_{j\ge0}\dot\Delta_jf,
\quad
f=\sum_{j\in\Z}\dot\Delta_jf
\text{ when }\widehat f(0)=0.
\]
For $r\in\R$, $1\le p<\infty$ and $1\le\rho\le\infty$,
the inhomogeneous Besov norm is defined by
\[
\|f\|_{B^r_{p,\rho}(\T_\lambda^2)}
:=
\begin{cases}
	\displaystyle
	\|\Delta_{-1}f\|_{L^p_\lambda}
	+\left(
	\sum_{j\ge0}
	\bigl(2^{rj}\|\dot\Delta_jf\|_{L^p_\lambda}\bigr)^\rho
	\right)^{1/\rho},
	& 1\le \rho<\infty,\\[3mm]
	\displaystyle
	\|\Delta_{-1}f\|_{L^p_\lambda}
	+\sup_{j\ge0}2^{rj}
	\|\dot\Delta_jf\|_{L^p_\lambda},
	& \rho=\infty.
\end{cases}
\]
For $r\in\R$, $1\le p<\infty$ and $1\le\rho\le\infty$,
the homogeneous Besov norm on zero-mean functions is defined by
\[
\|f\|_{\dot B^r_{p,\rho}(\T_\lambda^2)}
:=
\begin{cases}
	\displaystyle
	\left(
	\sum_{j\in\Z}
	\bigl(2^{rj}\|\dot\Delta_jf\|_{L^p_\lambda}\bigr)^\rho
	\right)^{1/\rho},
	& 1\le \rho<\infty,\\[3mm]
	\displaystyle
	\sup_{j\in\Z}2^{rj}
	\|\dot\Delta_jf\|_{L^p_\lambda},
	& \rho=\infty.
\end{cases}
\]
In particular, for $0<r<1$, the Besov norms with $\rho=\infty$ admit the following difference characterizations:

\begin{align*}
	\|f\|_{B^r_{p,\infty}(\T_\lambda^2)}
	\sim
	\|f\|_{L^p_\lambda}
	+\sup_{0<|h|\le1}
	\frac{\|\delta_hf\|_{L^p_\lambda}}{|h|^r},\quad
	\|f\|_{\dot B^r_{p,\infty}(\T_\lambda^2)}
	\sim
	\sup_{h\in\R^2\setminus\{0\}}
	\frac{\|\delta_hf\|_{L^p_\lambda}}{|h|^r}.
\end{align*}

The remainder of this paper is organized as follows.
In Section \ref{sec:prelim}, we introduce the framework of stationary martingale solutions, the required preliminary results,
and establish the scalar KHM relation for the potential vorticity $q$ and the tensor KHM relation for the weighted velocity $w$.
Based on these results, Section \ref{sec:direct} is devoting to proving the direct cascade theorem, and Section \ref{sec:inverse} is devoting to proving the inverse cascade theorem and Theorem \ref{thm:large-scale-combined-flux}.
Finally, we will prove Theorems
\ref{thm:direct-besov-obstruction} and \ref{thm:inverse-besov-obstruction} in Section \ref{sec:necessary}.

\section{Preliminaries and K\'arm\'an--Howarth--Monin relations}\label{sec:prelim}

In this section we first recall stationary martingale solutions and their regularity.
We then establish the scalar KHM relation for the potential vorticity $q$
and the tensor KHM relation for the weighted velocity $w$,
which will be used in the proofs of the cascade flux laws.

\subsection{Stationary martingale solutions}\label{subsec:stationary}

We list the definition of solution to equation \eqref{eq:model}
and present the existence and invariant measure results needed to construct stationary martingale solutions.

\begin{definition}[Martingale solution]\label{def:martingale}
	Fix $\nu,\alpha,\kappa>0$, $\gamma\ge0$, and $\lambda\ge1$.
	A martingale solution to equation \eqref{eq:model} consists of a stochastic basis
	$\bigl(\Omega,\mathcal F,(\mathcal F_t)_{t\ge0},
	\mathbb P,\{W_j\}_{j\ge1}\bigr)$
	and an $L_0^2(\T_\lambda^2)$-valued process $q$
	satisfying the following conditions:
	\begin{enumerate}
		\item[(i)]
		$(\Omega,\mathcal F,\mathbb P)$ is a complete probability space,
		$(\mathcal F_t)_{t\ge0}$ is a filtration satisfying the usual conditions,
		and $\{W_j\}_{j\ge1}$ is a sequence of independent standard
		one-dimensional Wiener processes with respect to this filtration.
		
		\item[(ii)]
		$q$ is progressively measurable with respect to $(\mathcal F_t)_{t\ge0}$,
		and, for every $T\in(0,\infty)$,
		\begin{equation*}
			q\in C([0,T];L_0^2(\T_\lambda^2))
			\cap L^2(0,T;H^1(\T_\lambda^2)),
			\quad \mathbb P\text{-a.s.}
		\end{equation*}
		
		\item[(iii)]
		For every real-valued test function
		$\varphi\in C^\infty(\T_\lambda^2;\R)
		\cap L_0^2(\T_\lambda^2)$
		and every $t\ge0$, the following identity holds:
		\begin{align}
			(q(t),\varphi)_\lambda
			&=(q(0),\varphi)_\lambda
			+\int_0^t(qu,\nabla\varphi)_\lambda\,ds
			-\nu\int_0^t(\nabla q,\nabla\varphi)_\lambda\,ds
			\nonumber\\
			&\quad
			-\alpha\int_0^t
			(\Lambda^{-\gamma}q,\Lambda^{-\gamma}\varphi)_\lambda\,ds
			+\sum_{j\ge1}\int_0^t
			(g_j^\lambda,\varphi)_\lambda\,dW_j(s),
			\quad \mathbb P\text{-a.s.}
			\label{eq:martingale-weak}
		\end{align}
	\end{enumerate}
\end{definition}

Now, we recall the existence and invariant measure results used below.

\begin{theorem}[\!\!\cite{ButoriCampolinaFlandoli2026}]\label{thm:wellposedness-invariant}
	Assume that $\varepsilon$ and $\eta$ are finite, and let
	$\nu,\alpha,\kappa>0$, $\gamma\ge0$, and $\lambda\ge1$ be fixed.
	Then, for every $q_0\in L_0^2(\T_\lambda^2)$,
	equation \eqref{eq:model} admits a martingale solution $q$
	in the sense of Definition \ref{def:martingale},
	and pathwise uniqueness holds.
	Moreover, $(q(t))_{t\ge0}$ is a Markov process whose transition semigroup
	has the Feller property on $L^2(\T_\lambda^2)$
	and admits at least one invariant probability measure $\mu$.
	For every $t\ge0$, the solution satisfies
	\begin{align}
		\mathbb E\|q(t)\|_\lambda^2
		&+
		2\int_0^t
		\mathbb E\left(
		\nu\|\nabla q(s)\|_\lambda^2
		+
		\alpha\|\Lambda^{-\gamma}q(s)\|_\lambda^2
		\right)\,ds
		=
		\mathbb E\|q_0\|_\lambda^2
		+
		2(\eta+\kappa^2\varepsilon)t.
		\label{eq:q-energy-equality}
	\end{align}
\end{theorem}

\begin{remark}\label{rem:invariant-uniqueness}
	Uniqueness and ergodicity of the invariant measure are also established in \cite{ButoriCampolinaFlandoli2026} under additional nondegeneracy conditions on the noise,
	whereas the existence of an invariant measure does not require these additional conditions.
	Our subsequent arguments require only the existence of at least one invariant probability measure,
	so we do not impose such additional conditions on the noise.
\end{remark}

\begin{definition}[Stationary martingale solution]\label{def:stationary}
	A martingale solution $q=(q(t))_{t\ge0}$ to equation \eqref{eq:model}
	is called statistically stationary if for every $\tau>0$,
	$q(\cdot+\tau)$ and $q(\cdot)$
	have the same law on the path space
	$C([0,\infty);L^2)$.
\end{definition}
An invariant measure from Theorem \ref{thm:wellposedness-invariant}
can be used to construct a stationary martingale solution.
Let $\mu$ be an invariant measure for the Markov semigroup,
choosing the initial value $q(0)$ with law $\mu$, we can get
a stationary martingale solution to equation \eqref{eq:model}.

Next, we establish estimates for stationary
martingale solutions, which ensure that the third-order structure functions
introduced above are well defined and justify the limiting arguments
in the derivation of the KHM relations.

\begin{proposition}
	\label{rem:stationary-regularity}
	Let $q$ be a stationary martingale solution to equation \eqref{eq:model}. Then, for every fixed $\nu,\alpha,\kappa>0$, $\gamma\ge0$, and $\lambda\ge1$, we have
	\begin{equation}\label{eq:quw estimate}
		\E\|q\|_{L^3_\lambda}^3<\infty,
		\quad
		\E\|u\|_{L^3_\lambda}^3<\infty,
		\quad
		\E\|w\|_{L^3_\lambda}^3<\infty.
	\end{equation}
	Furthermore, for every $T>0$, $1\le p<\infty$,
	and every stationary process $X(t)$, it holds that
	\[
	\frac1T\E\int_0^T
	\|X(t)\|_{L^p_\lambda}^p\,dt
	=
	\E\|X\|_{L^p_\lambda}^p.
	\]
	Then, for each fixed $T>0$,
	the $L^3_{\omega,t,x}$ norms of $q$, $u$, and $w$
	are bounded.
\end{proposition}

\begin{proof}
	Throughout the proof,  we omit the time variable when no confusion can arise.
	The It\^o calculations below can be justified by a standard
	smooth truncation and limiting argument.
	First, periodicity and $\nabla\cdot u=0$ imply
	
	\[
	(u\cdot\nabla q,q)_\lambda
	=
	\frac12\fint_{\T_\lambda^2}
	u\cdot\nabla(q^2)\,dx
	=0.
	\]
	Thus, applying It\^o's formula to $\|q(t)\|_\lambda^2$,  we have
	\begin{align*}
		\mathrm d\|q\|_\lambda^2
		&+
		2\left(
		\nu\|\nabla q\|_\lambda^2
		+\alpha\|\Lambda^{-\gamma}q\|_\lambda^2
		\right)\,\mathrm dt
		=
		2(\eta+\kappa^2\varepsilon) dt
		+
		2\sum_{j\ge1}
		(q,g_j^\lambda)_\lambda\,\mathrm dW_j(t).
	\end{align*}
	Integrating this identity over $[0,T]$, taking expectations,
	and using stationarity, we obtain
	\[
	\nu\E\|\nabla q\|_\lambda^2
	+\alpha\E\|\Lambda^{-\gamma}q\|_\lambda^2
	=\eta+\kappa^2\varepsilon,
	\]
	which is the stationary balance \eqref{eq:balance-q}.
	In particular, one has $\E\|\nabla q\|_\lambda^2
	<\infty$.
	Since $q\in H^1(\T_\lambda^2)\cap L_0^2(\T_\lambda^2)$,
	By the Poincar\'e inequality, we get
	\[
	\E\|q\|_\lambda^2
	\le
	\left(\frac{\lambda}{2\pi}\right)^2
	\E\|\nabla q\|_\lambda^2<\infty.
	\]
	
	We next show that $q$ has a finite fourth moment in $L^2_\lambda$,
	that is, $\E\|q\|_\lambda^4<\infty.$
	Applying It\^o's formula to $\|q\|_\lambda^4$, we find that
	\begin{align*}
		\mathrm d\|q\|_\lambda^4
		={}&-4\|q\|_\lambda^2
		\left(
		\nu\|\nabla q\|_\lambda^2
		+\alpha\|\Lambda^{-\gamma}q\|_\lambda^2
		\right)\,\mathrm dt
		+4(\eta+\kappa^2\varepsilon)
		\|q\|_\lambda^2\,\mathrm dt\\
		&+4\sum_{j\ge1}(q,g_j^\lambda)_\lambda^2\,\mathrm dt
		+4\|q\|_\lambda^2
		\sum_{j\ge1}(q,g_j^\lambda)_\lambda\,\mathrm dW_j.
	\end{align*}
	Recall that
	$\sum_{j\ge1}\|g_j^\lambda\|_\lambda^2
	=2(\eta+\kappa^2\varepsilon),$
	hence we have
	\begin{equation*}\label{eq:noise-estimate}
		\sum_{j\ge1}(q,g_j^\lambda)_\lambda^2
		\le
		2(\eta+\kappa^2\varepsilon)\|q\|_\lambda^2.
	\end{equation*}
	Combining this estimate with the Poincar\'e inequality
	$\|\nabla q\|_\lambda^2
	\ge
	\left(\frac{2\pi}{\lambda}\right)^2
	\|q\|_\lambda^2,$
	and noting that $\alpha\|\Lambda^{-\gamma}q\|_\lambda^2\ge0$,
	we get
	\begin{align*}
		\mathrm d\|q\|_\lambda^4
		&\le
		-4\nu\|q\|_\lambda^2\|\nabla q\|_\lambda^2\,\mathrm dt
		+12(\eta+\kappa^2\varepsilon)\|q\|_\lambda^2\,\mathrm dt
		+
		4\|q\|_\lambda^2
		\sum_{j\ge1}(q,g_j^\lambda)_\lambda\,\mathrm dW_j(t)\\
		&\le
		-4\nu\left(\frac{2\pi}{\lambda}\right)^2
		\|q\|_\lambda^4\,\mathrm dt
		+12(\eta+\kappa^2\varepsilon)\|q\|_\lambda^2\,\mathrm dt
		+4\|q\|_\lambda^2
		\sum_{j\ge1}(q,g_j^\lambda)_\lambda\,\mathrm dW_j(t).
	\end{align*}
	Integrating over $[0,T]$, taking expectations, using
	the truncation justification and stationarity,  we have
	\[
	4\nu\left(\frac{2\pi}{\lambda}\right)^2
	\E\|q\|_\lambda^4
	\le
	12(\eta+\kappa^2\varepsilon)\E\|q\|_\lambda^2.
	\]
	Since $\E\|q\|_\lambda^2<\infty$ and $\nu>0$,
	it follows that $\E\|q\|_\lambda^4<\infty.$
	The Gagliardo--Nirenberg inequality on $\T_\lambda^2$
	and the Cauchy--Schwarz inequality  imply
	\begin{align*}
		\E\|q\|_{L^3_\lambda}^3
		\le
		C_\lambda\E\left(
		\|q\|_\lambda^2\|\nabla q\|_\lambda
		\right)
		\le
		C_\lambda
		\left(\E\|q\|_\lambda^4\right)^{1/2}
		\left(\E\|\nabla q\|_\lambda^2\right)^{1/2}
		<\infty.
	\end{align*}
	
	We begin to prove the regularity of $u$ and $w$.
	For every $k\in\mathbb Z_\lambda^2\setminus\{0\}$,
	the Fourier coefficients of
	$u=\nabla^\perp A_\kappa^{-1}q$ and
	$w=R^\perp A_\kappa^{-1/2}q$ satisfy
	\begin{equation}\label{eq:uwq fourier}
	\widehat u(k)
	=
	\frac{ik^\perp}{\kappa^2+|k|^2}\widehat q(k),
	\quad
	\widehat w(k)
	=
	\frac{ik^\perp}
	{|k|(\kappa^2+|k|^2)^{1/2}}\widehat q(k),
	\end{equation}
	where $k^\perp=(-k_2,k_1)$.
	Since $|k^\perp|=|k|$, the squared moduli are
	\[
	|\widehat u(k)|^2
	=
	\frac{|k|^2}{(\kappa^2+|k|^2)^2}
	|\widehat q(k)|^2,
	\quad
	|\widehat w(k)|^2
	=
	\frac{1}{\kappa^2+|k|^2}
	|\widehat q(k)|^2.
	\]
	Notice that
	\[
	\frac{1+|k|^2}{\kappa^2+|k|^2}
	=
	\frac{1}{\kappa^2+|k|^2}
	+\frac{|k|^2}{\kappa^2+|k|^2}
	\le \kappa^{-2}+1,
	\]
	and
	\[
	\frac{(1+|k|^2)|k|^2}
	{(\kappa^2+|k|^2)^2}
	=
	\frac{1+|k|^2}{\kappa^2+|k|^2}
	\frac{|k|^2}{\kappa^2+|k|^2}
	\le \kappa^{-2}+1,
	\]
	by Parseval's identity, we obtain
	\begin{align*}
		\|u\|_\lambda^2+\|\nabla u\|_\lambda^2
		=
		\sum_{k\in\mathbb Z_\lambda^2\setminus\{0\}}
		(1+|k|^2)|\widehat u(k)|^2
		=
		\sum_{k\in\mathbb Z_\lambda^2\setminus\{0\}}
		\frac{(1+|k|^2)|k|^2}
		{(\kappa^2+|k|^2)^2}
		|\widehat q(k)|^2
		\le
		(1+\kappa^{-2})\|q\|_\lambda^2.
	\end{align*}
	And the same bound holds for $w$.
	The Sobolev embedding $H^1(\T_\lambda^2)\hookrightarrow L^3(\T_\lambda^2)$ implies
	\begin{align*}
		\|u\|_{L^3_\lambda}
		\le
		C_\lambda
		\left(
		\|u\|_\lambda^2+\|\nabla u\|_\lambda^2
		\right)^{1/2}
		\le C_{\kappa,\lambda}\|q\|_\lambda.
	\end{align*}
	Therefore, by H\"older's inequality, one has
	\begin{align*}
		\E\|u\|_{L^3_\lambda}^3
		\le C_{\kappa,\lambda}^3\E\|q\|_\lambda^3
		\le C_{\kappa,\lambda}^3
		\left(\E\|q\|_\lambda^4\right)^{3/4}
		<\infty.
	\end{align*}
	The same argument shows that
	$\E\|w\|_{L^3_\lambda}^3<\infty.$
	Finally, stationarity and Tonelli's theorem imply
	$q,u,w\in L^3(\Omega\times(0,T)\times\T_\lambda^2)$
	for every $T<\infty$.
\end{proof}

\begin{lemma}\label{lem:structure-functions}
	Let $q$ be a stationary martingale solution to equation \eqref{eq:model}. Then, for every fixed $\nu,\alpha,\kappa>0$, $\gamma\ge0$, and $\lambda\ge1$,
	 the third-order structure functions
	$\overline{\mathfrak D}$, $\overline D$, and
	$\overline D_\parallel$ defined below
	are well defined and bounded on $(0,\infty)$.
	Moreover, all three are continuous on $(0,\infty)$ and satisfy
	\[
	\lim_{\ell\to0}\overline{\mathfrak D}(\ell)
	=
	\lim_{\ell\to0}\overline D(\ell)
	=
	\lim_{\ell\to0}\overline D_\parallel(\ell)
	=0.
	\]
\end{lemma}

\begin{proof}
	By \eqref{eq:quw estimate} and H\"older's inequality, we get
	\begin{align*}
		\E\fint_{\mathbb S^1}\fint_{\T_\lambda^2}
		|\delta_{\ell n}q|^2
		|\delta_{\ell n}u\cdot n|\,dx\,dn
		&\le
		\E\fint_{\mathbb S^1}
		\|\delta_{\ell n}q\|_{L^3_\lambda}^2
		\|\delta_{\ell n}u\|_{L^3_\lambda}\,dn\lesssim
		\E\left(
		\|q\|_{L^3_\lambda}^2
		\|u\|_{L^3_\lambda}
		\right)\\
		&\lesssim
		\left(\E\|q\|_{L^3_\lambda}^3\right)^{2/3}
		\left(\E\|u\|_{L^3_\lambda}^3\right)^{1/3}
		<\infty.
	\end{align*}
	For the two velocity structure functions, $|\delta_{\ell n}u\cdot n|\le|\delta_{\ell n}u|$, so
	\begin{align*}
		\E\fint_{\mathbb S^1}\fint_{\T_\lambda^2}
		\left(
		|\delta_{\ell n}u|^2|\delta_{\ell n}u\cdot n|
		+
		|\delta_{\ell n}u\cdot n|^3
		\right)\,dx\,dn
		\lesssim\E\|u\|_{L^3_\lambda}^3
		<\infty.
	\end{align*}
	The continuity follows from $u,q\in L^3_{\omega,x}$
	and the continuity of shifts in $L^3_x$,
	i.e.,
	\[
	\lim_{y\to0}
	\E\fint_{\T_\lambda^2}
	|u(x+y)-u(x)|^3\,dx=0,
	\quad
	\lim_{y\to0}
	\E\fint_{\T_\lambda^2}
	|q(x+y)-q(x)|^3\,dx=0.
	\]
	Thus, all three structure functions tend to zero
	as $\ell\to0$.
\end{proof}

The following identities relate the two-point correlations of
the potential vorticity $q$ to those of the weighted velocity $w$,
with analogous relations for the corresponding noise coefficients, which will be useful in the proof of the
Yaglom-type flux law \eqref{eq:direct-q}.

\begin{lemma}\label{lem:two-point-fourier}
	Let $q\in L_0^2(\T_\lambda^2)$,
	set $w=R^\perp A_\kappa^{-1/2}q$. For every $y\in\R^2$, it holds that
	\[
	(q,T_yq)_\lambda
	-\kappa^2(w,T_yw)_\lambda
	=(\nabla w,T_y\nabla w)_\lambda,
	\]
	and
	\[
	(\Lambda^{-\gamma}q,T_y\Lambda^{-\gamma}q)_\lambda
	-\kappa^2(\Lambda^{-\gamma}w,T_y\Lambda^{-\gamma}w)_\lambda
	=
	(\Lambda^{1-\gamma}w,T_y\Lambda^{1-\gamma}w)_\lambda.
	\]
	Moreover, for every $j\ge1$, we have
	\[
	(g_j^\lambda,T_yg_j^\lambda)_\lambda
	-\kappa^2(r_j^\lambda,T_yr_j^\lambda)_\lambda
	=
	(\nabla r_j^\lambda,T_y\nabla r_j^\lambda)_\lambda.
	\]
\end{lemma}

\begin{proof}
	By \eqref{eq:uwq fourier}, we get
	\[
	\widehat w(k)
	=
	\frac{ik^\perp}{|k|(|k|^2+\kappa^2)^{1/2}}
	\widehat q(k),
	\]
	and hence
	\begin{equation}\label{eq:fourier-q-w-mode}
		|\widehat q(k)|^2
		=(|k|^2+\kappa^2)|\widehat w(k)|^2.
	\end{equation}
	In particular, $w\in H^1(\T_\lambda^2;\R^2)$,
	and the same argument applies to every $r_j^\lambda$.
	For every real-valued scalar field $f\in L^2(\T_\lambda^2)$,
	Parseval's identity and the conjugate symmetry
	of its Fourier coefficients give
	\begin{equation}\label{eq:two-point-parseval-scalar}
		(f,T_yf)_\lambda
		=
		\sum_{k\in\mathbb Z_\lambda^2}
		|\widehat f(k)|^2e^{ik\cdot y}.
	\end{equation}
	Applying the same identity componentwise,
	for a vector field $v\in L^2(\T_\lambda^2;\R^2)$, we conclude that
	\begin{equation}\label{eq:two-point-parseval-vector}
		(v,T_yv)_\lambda
		=
		\sum_k|\widehat v(k)|^2e^{ik\cdot y}.
	\end{equation}
	If $v\in H^1(\T_\lambda^2;\R^2)$, then
	\begin{equation}\label{eq:two-point-parseval-gradient}
		(\nabla v,T_y\nabla v)_\lambda
		=
		\sum_k|k|^2|\widehat v(k)|^2e^{ik\cdot y}.
	\end{equation}
	All the above series converge absolutely.
	Combining \eqref{eq:fourier-q-w-mode} with
	\eqref{eq:two-point-parseval-scalar}--\eqref{eq:two-point-parseval-gradient}, one
	has
	\[
	\begin{aligned}
		(q,T_yq)_\lambda-\kappa^2(w,T_yw)_\lambda
		=
		\sum_{k\ne0}
		\left(
		|\widehat q(k)|^2-\kappa^2|\widehat w(k)|^2
		\right)e^{ik\cdot y}
		=
		\sum_{k\ne0}|k|^2|\widehat w(k)|^2e^{ik\cdot y}
		=
		(\nabla w,T_y\nabla w)_\lambda,
	\end{aligned}
	\]
	which completes the proof of the first identity.
	For the second identity,
	multiplying the Fourier identity \eqref{eq:fourier-q-w-mode} by $|k|^{-2\gamma}$, we find
	\[
	\begin{aligned}
		(\Lambda^{-\gamma}q,T_y\Lambda^{-\gamma}q)_\lambda
		-\kappa^2(\Lambda^{-\gamma}w,T_y\Lambda^{-\gamma}w)_\lambda
		&=
		\sum_{k\ne0}|k|^{-2\gamma}
		\left(
		|\widehat q(k)|^2-\kappa^2|\widehat w(k)|^2
		\right)e^{ik\cdot y}\\
		&=
		\sum_{k\ne0}|k|^{2-2\gamma}
		|\widehat w(k)|^2e^{ik\cdot y}\\
		&=
		(\Lambda^{1-\gamma}w,T_y\Lambda^{1-\gamma}w)_\lambda.
	\end{aligned}
	\]
	Finally, for every $j\ge1$,
	the definition $r_j^\lambda=R^\perp A_\kappa^{-1/2}g_j^\lambda$ implies
	\[
	|\widehat g_j^\lambda(k)|^2
	=
	(|k|^2+\kappa^2)|\widehat r_j^\lambda(k)|^2,
	\quad k\ne0,
	\]
	 therefore, by Parseval's identity, we get
	\[
	\begin{aligned}
		(g_j^\lambda,T_yg_j^\lambda)_\lambda
		-\kappa^2(r_j^\lambda,T_yr_j^\lambda)_\lambda
		&=
		\sum_{k\ne0}
		\left(
		|\widehat g_j^\lambda(k)|^2
		-\kappa^2|\widehat r_j^\lambda(k)|^2
		\right)e^{ik\cdot y}\\
		&=
		\sum_{k\ne0}|k|^2
		|\widehat r_j^\lambda(k)|^2e^{ik\cdot y}
		=
		(\nabla r_j^\lambda,T_y\nabla r_j^\lambda)_\lambda.
	\end{aligned}
	\]
	This completes the proof of Lemma \ref{lem:two-point-fourier}.
\end{proof}

\subsection{The K\'arm\'an--Howarth--Monin relation}\label{subsec:khm}

We use the KHM relations to derive the dual cascade flux laws.
The corresponding two-point correlation equation was first derived
by von K\'arm\'an and Howarth \cite{vonKarmanHowarth1938}
for the three-dimensional Navier--Stokes turbulence
and subsequently generalized by Monin \cite{Monin1959}.
For the two-dimensional turbulence, Eyink \cite{Eyink1996}
used analogous two-point balances to study exact cascade relations
arising from vorticity conservation.
For equation \eqref{eq:model}, the KHM relations contain,
in addition to the third-order nonlinear flux,
two-point correlation terms associated with viscous dissipation,
linear damping, and stochastic forcing.
We next establish the scalar KHM relation for the potential vorticity $q$
and the tensor KHM relation for the weighted velocity $w$.
Both relations are used in the direct cascade analysis,
and the tensor relation is also used in the proof of the inverse cascade.
\subsubsection{The potential-vorticity KHM relation}

We define the two-point correlations of the potential vorticity and the noise by
\begin{align*}
	\mathfrak B(y)=\E\fint_{\T_\lambda^2}q(x)&q(x+y)\,dx,\quad
	\mathfrak G(y)=\E\fint_{\T_\lambda^2}
	\Lambda^{-\gamma}q(x)\Lambda^{-\gamma}q(x+y)\,dx,\\
	&\quad\mathfrak a(y)=\frac12\sum_{j\ge1}\fint_{\T_\lambda^2}
	g_j^\lambda(x)g_j^\lambda(x+y)\,dx,
\end{align*}
and the corresponding potential-vorticity flux structure function by
\begin{equation*}
	~\mathfrak D(y)=\E\fint_{\T_\lambda^2}|\delta_yq(x)|^2\delta_yu(x)\,dx.
\end{equation*}
	Under Assumption~\ref{ass:noise},
	one can check the quantities defined above are
	uniformly bounded in $y$ and at least $C^2$.
	
The KHM relation for the potential vorticity $q$ is an identity relating the two-point correlations $\mathfrak B, \mathfrak G, \mathfrak a$ to the third-order flux $\mathfrak D$, as stated in the following proposition.
\begin{proposition}[Potential vorticity KHM relation]\label{prop:scalar-khm}
	Let $q$ be a stationary martingale solution to \eqref{eq:model}. Then the following KHM relation holds:
	\begin{equation}\label{eq:scalar-khm-strong}
		\nabla\cdot \mathfrak D(y)
		=-4\nu\Delta \mathfrak B(y)+4\alpha \mathfrak G(y)-4\mathfrak a(y).
	\end{equation}
\end{proposition}

\begin{proof}
	Let $\rho\in C_c^\infty(\R^2)$ be nonnegative and satisfy
	$\int_{\R^2}\rho(x)\,dx=1$.
	For each $\delta>0$, define
	\begin{equation*}\label{eq:mollifier-definition}
		\rho_\delta(x)=\delta^{-2}\rho(x/\delta),
		\quad
		f^\delta=\rho_\delta*f.
	\end{equation*}
	Convolving the potential-vorticity equation with $\rho_\delta$
	yields the following mollified equation:
	\begin{equation}\label{eq:q-mollified-new}
		dq^\delta(t,x)+\diver(uq)^\delta(t,x)\,dt
		-\nu\Delta q^\delta(t,x)\,dt
		+\alpha\Lambda^{-2\gamma}q^\delta(t,x)\,dt
		=\sum_{j\ge1}g_j^{\lambda,\delta}(x)\,dW_j(t).
	\end{equation}
	For fixed $y\in\R^2$, applying the stochastic product rule to $q^\delta(t,x)q^\delta(t,x+y)$, we get
	\begin{align}
		d\bigl(q^\delta(t,x)q^\delta(t,x+y)\bigr)
		&=dq^\delta(t,x)q^\delta(t,x+y)
		+q^\delta(t,x)dq^\delta(t,x+y)\notag\\
		&\quad+d\bigl[q^\delta(\cdot,x),q^\delta(\cdot,x+y)\bigr]_t,
		\label{eq:q-product-rule-new}
	\end{align}
	where
	$[q^\delta(\cdot,x),q^\delta(\cdot,x+y)](t)$
	denotes the cross variation of $q^\delta(\cdot,x)$ and $q^\delta(\cdot,x+y)$ and satisfies
	\begin{align*}
		[q^\delta(\cdot,x),q^\delta(\cdot,x+y)](t)
		&=
		\left[
		\sum_{i\ge1}g_i^{\lambda,\delta}(x)W_i,\,
		\sum_{j\ge1}g_j^{\lambda,\delta}(x+y)W_j
		\right](t)\\
		&=
		\sum_{i,j\ge1}
		g_i^{\lambda,\delta}(x)
		g_j^{\lambda,\delta}(x+y)
		[W_i,W_j](t)\\
		&=
		t\,\mathfrak C^\delta(x,x+y)
	\end{align*}
	with
	\[
	\mathfrak C^\delta(x,x+y)
	=
	\sum_{j\ge1}
	g_j^{\lambda,\delta}(x)
	g_j^{\lambda,\delta}(x+y).
	\]
	Integrating \eqref{eq:q-product-rule-new} with respect to $x$, using \eqref{eq:q-mollified-new}, and integrating by parts, we obtain
	\begin{align*}
d\fint_{\T_\lambda^2}q^\delta(t,x)q^\delta(t,x+y)\,dx&=
		\sum_{j=1}^2\partial_{y_j}\fint_{\T_\lambda^2}
		\Bigl[(u^{j}q)^\delta(t,x)q^\delta(t,x+y)
		-q^\delta(t,x)(u^{j}q)^\delta(t,x+y)\Bigr]dx\,dt\notag\\
		&\quad+2\nu\Delta_y\fint_{\T_\lambda^2}q^\delta(t,x)q^\delta(t,x+y)\,dx\,dt\notag\\
		&\quad-2\alpha\fint_{\T_\lambda^2}
		(\Lambda^{-\gamma}q)^\delta(t,x)(\Lambda^{-\gamma}q)^\delta(t,x+y)\,dx\,dt\notag\\
		&\quad+\sum_{j\ge1}\fint_{\T_\lambda^2}
		g_j^{\lambda,\delta}(x)g_j^{\lambda,\delta}(x+y)\,dx\,dt\notag\\
		&\quad+\sum_{j\ge1}\fint_{\T_\lambda^2}
		\Bigl[g_j^{\lambda,\delta}(x)q^\delta(t,x+y)
		+q^\delta(t,x)g_j^{\lambda,\delta}(x+y)\Bigr]dx\,dW_j(t).
	\end{align*}
	Integrating over $[0,T]$ and taking expectations, one has
\begin{align}\label{eq:mollifier-q-KHM}
\begin{split}
 \mathfrak B^\delta(T,y)-\mathfrak B^\delta(0,y)
		&=\frac12\sum_{j=1}^2\partial_{y_j}\int_0^T\mathfrak D_j^\delta(t,y)\,dt
		+2\nu\int_0^T\Delta_y\mathfrak B^\delta(t,y)\,dt\\
		&\quad-2\alpha\int_0^T\mathfrak G^\delta(t,y)\,dt+2T\mathfrak a^\delta(y),	
\end{split}
\end{align}
	where
	\begin{align*}
		\mathfrak B^\delta(t,y)=\E\fint_{\T_\lambda^2}q^\delta(t,x)q^\delta(t,x+y)\,&dx,\ \
		\mathfrak G^\delta(t,y)=\E\fint_{\T_\lambda^2}
		(\Lambda^{-\gamma}q)^\delta(t,x)(\Lambda^{-\gamma}q)^\delta(t,x+y)\,dx,\\
		\mathfrak a^\delta(y)&=\frac12\sum_j\fint_{\T_\lambda^2}
		g_j^{\lambda,\delta}(x)g_j^{\lambda,\delta}(x+y)\,dx,
	\end{align*}
	and
\begin{align*}
\mathfrak D_j^\delta(t,y)=2\E\fint_{\T_\lambda^2}
\Bigl[(u^{j}q)^\delta(t,x)q^\delta(t,x+y)
-q^\delta(t,x)(u^{j}q)^\delta(t,x+y)\Bigr]dx.
\end{align*}
	
We now let $\delta\to0$ to obtain the two-point balance relation satisfied by $q$. For convenience, we use component notation below and adopt the Einstein summation convention for repeated indices. We first consider the two-point correlation terms. Note that $\|q(t)\|_{L^2_{\omega,x}}$ is finite. Since
	$\|q^\delta(t)-q(t)\|_{L_x^2}
	\le C\|q(t)\|_{L_x^2}$ and
	$\|q^\delta(t)-q(t)\|_{L_x^2}\to0,
	\text{ as }\delta\to0$
	for almost every $\omega$, the dominated convergence theorem gives
	$\|q^\delta(t)-q(t)\|_{L^2_{\omega,x}}
	\to0.$ Hence, for every fixed $t\ge0$, we find that
\begin{align*}
		|\mathfrak B^\delta(t,y)-\mathfrak B(t,y)|
		&=
		\left|
		\mathbb E\fint_{\T_\lambda^2}
		\Bigl(
		q^\delta(t,x)q^\delta(t,x+y)
		-q(t,x)q(t,x+y)
		\Bigr)\,dx
		\right|\\
		&\lesssim
		\|q^\delta(t)-q(t)\|_{L^2_{\omega,x}}
		\|T_yq^\delta(t)\|_{L^2_{\omega,x}}
		+
		\|q(t)\|_{L^2_{\omega,x}}
		\|T_yq^\delta(t)-T_yq(t)\|_{L^2_{\omega,x}}\\
		&\lesssim
		\|q(t)\|_{L^2_{\omega,x}}
		\|q^\delta(t)-q(t)\|_{L^2_{\omega,x}}
		\to0 \text{ as } \delta\to0.
	\end{align*}
	Similarly, \eqref{eq:balance-q} and stationarity imply
	$\|\nabla q\|_{L^2_{\omega,t,x}}<\infty$.
	Since
	$\|\nabla q^\delta-\nabla q\|_{L_x^2}
	\le C\|\nabla q\|_{L_x^2}$
	and
	$\|\nabla q^\delta-\nabla q\|_{L_x^2}\to0$
	as $\delta\to0$ for $\mathbb P\otimes dt$-almost every $(\omega,t)$,
	the dominated convergence theorem yields
	$\|\nabla q^\delta-\nabla q\|_{L^2_{\omega,t,x}}\to0$.
	It follows that
	\begin{align*}
&\left|\int_0^T\!\!\bigl(\Delta_y\mathfrak B^\delta(t,y)-\Delta_y\mathfrak B(t,y)\bigr)\,dt\right|
\!=\!\left|\mathbb E\!\int_0^T\!\!\!\fint_{\T_\lambda^2}
		\Bigl(\nabla q\cdot T_y\nabla q-\nabla q^\delta\cdot T_y\nabla q^\delta\Bigr)\,dx\,dt\right|\\
		&=\left|\mathbb E\!\int_0^T\!\!\!\fint_{\T_\lambda^2}
		\Bigl((\nabla q-\nabla q^\delta)\cdot T_y\nabla q^\delta
		+\nabla q\cdot T_y(\nabla q-\nabla q^\delta)\Bigr)\,dx\,dt\right|\\
		&\lesssim
		\|\nabla q^\delta-\nabla q\|_{L^2_{\omega,t,x}}
		\|T_y\nabla q^\delta\|_{L^2_{\omega,t,x}}
		+\|\nabla q\|_{L^2_{\omega,t,x}}
		\|T_y(\nabla q^\delta-\nabla q)\|_{L^2_{\omega,t,x}}\\
		&\lesssim
		\|\nabla q\|_{L^2_{\omega,t,x}}
		\|\nabla q^\delta-\nabla q\|_{L^2_{\omega,t,x}}
		\to0 \text{ as } \delta\to0.
	\end{align*}
	 Similarly, since
	$\|\Lambda^{-\gamma}q\|_{L^2_{\omega,t,x}}<\infty$
	by \eqref{eq:balance-q} and stationarity, we obtain
	\[
	\int_0^T
	\bigl(\mathfrak G^\delta(t,y)-\mathfrak G(t,y)\bigr)\,dt
	\to0,
	\quad \delta\to0.
	\]
	The dominated convergence theorem also gives
	$\sum_{j\ge1}\|g_j^{\lambda,\delta}-g_j^\lambda\|_{L_x^2}^2\to0\text{ as }\delta\to0,$
	and hence
	\[
	|\mathfrak a^\delta(y)-\mathfrak a(y)|
	\le
	\left(
	\sum_{j\ge1}
	\|g_j^{\lambda,\delta}-g_j^\lambda\|_{L_x^2}^2
	\right)^{1/2}
	\left(
	\sum_{j\ge1}\|g_j^\lambda\|_{L_x^2}^2
	\right)^{1/2}
	\to0,
	\quad \delta\to0.
	\]
Finally, the convergence of $\|q^\delta-q\|_{L^3_{\omega,t,x}}\to0 ~\text{and}~
\|(u^{j}q)^\delta-u^{j}q\|_{L^{3/2}_{\omega,t,x}}\to0$ as $\delta\to0$ implies
\[
	\begin{aligned}
		&\left|
		\mathbb E\int_0^T\fint_{\T_\lambda^2}
		\Bigl[
		(u^{k}q)^\delta T_yq^\delta
		-q^\delta T_y(u^{k}q)^\delta
		-u^{k}q\,T_yq
		+q\,T_y(u^{k}q)
		\Bigr]\,dx\,dt
		\right|\\
		&\le
		\|(u^{k}q)^\delta-u^{k}q\|_{L^{3/2}_{\omega,t,x}}
		\|q^\delta\|_{L^3_{\omega,t,x}}
		+\|u^{k}q\|_{L^{3/2}_{\omega,t,x}}
		\|q^\delta-q\|_{L^3_{\omega,t,x}}\\
		&\quad+
		\|q^\delta-q\|_{L^3_{\omega,t,x}}
		\|(u^{k}q)^\delta\|_{L^{3/2}_{\omega,t,x}}
		+\|q\|_{L^3_{\omega,t,x}}
		\|(u^{k}q)^\delta-u^{k}q\|_{L^{3/2}_{\omega,t,x}}
		\to0.
	\end{aligned}
	\]
Then, it holds that
	\[
	\int_0^T\mathfrak D_j^\delta(t,y)\,dt
	\to
	2\mathbb E\int_0^T
	\fint_{\T_\lambda^2}
	\bigl(
	u^{j}q\,T_yq-q\,T_y(u^{j}q)
	\bigr)\,dx\,dt .
	\]
	Since
	$\mathfrak D(y)
	=
	\mathbb E\fint_{\T_\lambda^2}
	|\delta_yq(t,x)|^2\delta_yu(t,x)\,dx,$
	one can show that
	\[
	\begin{aligned}
		\nabla_y\cdot \mathfrak D(y)
		=
		2\mathbb E\sum_{k=1}^2
		\partial_{y_k}
		\fint_{\T_\lambda^2}
		\bigl(
		u^{k}q\,T_yq-q\,T_y(u^{k}q)
		\bigr)\,dx.
	\end{aligned}
	\]
	Therefore, we have
\begin{align*}
\sum_{j=1}^2\partial_{y_j}\int_0^T\mathfrak D_j^\delta(t,y)\,dt \to \int_0^T\nabla_y\cdot \mathfrak D(y)\,dt.
\end{align*}
We thus pass to the limit in \eqref{eq:mollifier-q-KHM} to obtain
\begin{align*}
\mathfrak B(T,y)-\mathfrak B(0,y)
=\frac12\int_0^T\nabla_y\cdot \mathfrak D(y)\,dt
+2\nu\int_0^T\Delta_y\mathfrak B(t,y)\,dt-2\alpha\int_0^T\mathfrak G(t,y)\,dt+2T\mathfrak a(y).
\end{align*}
By the  stationarity of $q$, the left-hand side vanishes, and the time integrals with respect to $t$ on the right-hand side can be eliminated. We obtain the KHM relation \eqref{eq:scalar-khm-strong}.
\end{proof}

Define the spherically averaged potential-vorticity flux structure function by
\begin{equation*}\label{eq:Dqbar-def-new}
	\overline{\mathfrak D}(\ell)
	:=\E\fint_{\mathbb S^1}\fint_{\T_\lambda^2}
	|\delta_{\ell n}q(x)|^2\,\delta_{\ell n}u(x)\cdot n\,dx\,dn,
\end{equation*}
and the spherically averaged correlation functions by
\begin{equation*}\label{eq:Bbar-def-new}
	\overline{\mathfrak B}(\ell)=\fint_{\mathbb S^1}\mathfrak B(\ell n)\,dn,\ \
	\overline{\mathfrak G}(\ell)=\fint_{\mathbb S^1}\mathfrak G(\ell n)\,dn,\ \
	\overline{\mathfrak a}(\ell)=\fint_{\mathbb S^1}\mathfrak a(\ell n)\,dn.
\end{equation*}

Integrating \eqref{eq:scalar-khm-strong} over the disk
$\{|y|\le\ell\}$, applying the divergence theorem, and
passing to polar coordinates, we obtain the following identity:

\begin{lemma}\label{lem:scalar-radial}
For each $\ell>0$, the following identity holds:
\begin{equation}\label{eq:scalar-radial}
\begin{aligned}
\begin{split}
\overline{\mathfrak D}(\ell)
&=-2\nu\ell\fint_{|y|\le\ell}\Delta_y\mathfrak B(y)\,dy
+2\alpha\ell\fint_{|y|\le\ell}\mathfrak G(y)\,dy
-2\ell\fint_{|y|\le\ell}\mathfrak a(y)\,dy\\
&=-4\nu\overline{\mathfrak B}'(\ell)
+\frac{4\alpha}{\ell}\int_0^\ell r\overline{\mathfrak G}(r)\,dr
-\frac4\ell\int_0^\ell r\overline{\mathfrak a}(r)\,dr.
\end{split}
\end{aligned}
\end{equation}
\end{lemma}


\subsubsection{The weighted-velocity KHM relation}
We next derive the KHM relation for the weighted velocity. Define the two-point correlation tensors by
\begin{align*}
 \Gamma(y)
:=\E\fint_{\T_\lambda^2}w(x)\otimes &w(x+y)\,dx,\ \
 G(y)
:=\E\fint_{\T_\lambda^2}
 \Lambda^{-\gamma}w(x)\otimes\Lambda^{-\gamma}w(x+y)\,dx,\\
 &a(y):=\frac12\sum_{j\ge1}\fint_{\T_\lambda^2}
 r_j^\lambda(x)\otimes r_j^\lambda(x+y)\,dx.
\end{align*}
For $j=1,2$, the corresponding third-order structure tensors are defined by
\begin{equation}\label{eq:Dj-def-new}
 D^j(y)
 =\E\fint_{\T_\lambda^2}
 \bigl(\delta_yu(x)\otimes\delta_yu(x)\bigr)\delta_yu^{j}(x)\,dx.
\end{equation}
	Given Assumption~\ref{ass:noise}
	and the third-moment estimates \eqref{eq:quw estimate},
		the quantities defined above are
	uniformly bounded in $y$ and at least $C^2$.

\begin{proposition}[Weighted velocity KHM relation]\label{prop:tensor-khm}
Let $q$ be a statistically stationary martingale solution to  \eqref{eq:model}, and let $\eta(y)=(\eta_{ij}(y))_{i,j=1}^2$ be a smooth, compactly supported test function of the form:
\begin{equation}\label{eq:radial-test}
 \eta(y)=\phi(|y|)I+\varphi(|y|)\widehat y\otimes\widehat y,
 \quad \widehat y=\frac{y}{|y|},
\end{equation}
where $\phi$ and $\varphi$ are smooth and compactly supported in $(0,\infty)$. Then the following KHM relation holds:
\begin{align}\label{eq:tensor-khm}
\begin{split}
 \sum_{j=1}^2\int_{\R^2}\partial_j\eta(y):D^j(y)\,dy
 ={}&4\nu\int_{\R^2}\Delta\eta(y):\Gamma(y)\,dy
 -4\alpha\int_{\R^2}\eta(y):G(y)\,dy\\
 &+4\int_{\R^2}\eta(y):a(y)\,dy.
\end{split}
\end{align}
\end{proposition}

\begin{proof}
Mollifying equation \eqref{eq:CHM-w}, we obtain
\begin{equation}\label{eq:w-mollified}
\begin{aligned}
 dw^\delta(t,x)
 &+K_\kappa\diver(u\otimes u)^\delta(t,x)\,dt
 +K_\kappa\nabla p^\delta(t,x)\,dt
 -\nu\Delta w^\delta(t,x)\,dt\\
 &+\alpha\Lambda^{-2\gamma}w^\delta(t,x)\,dt
 =\sum_{j\ge1}r_j^{\lambda,\delta}(x)\,dW_j(t).
\end{aligned}
\end{equation}
For each fixed \(x\in\T_\lambda^2\), the mollified equation can be viewed as a finite-dimensional stochastic differential equation for \(w^\delta(t,x)\in\R^2\). Fixed \(y\in\R^2\), applying the stochastic product rule to $w^\delta(t,x)\otimes w^\delta(t,x+y)$ gives
\begin{align}
 d\bigl(w^\delta(t,x)\otimes w^\delta(t,x+y)\bigr)
&=dw^\delta(t,x)\otimes w^\delta(t,x+y)
 +w^\delta(t,x)\otimes dw^\delta(t,x+y)\notag\\
 &\quad+d\bigl[w^\delta(\cdot,x),w^\delta(\cdot,x+y)\bigr](t),
 \label{eq:tensor-product-rule-new}
\end{align}
where
$\bigl[w^\delta(\cdot,x),w^\delta(\cdot,x+y)\bigr](t)$
denotes the cross variation of \(w^\delta(\cdot,x)\) and \(w^\delta(\cdot,x+y)\) and is given by
\[
\begin{aligned}
	\bigl[w^\delta(\cdot,x),w^\delta(\cdot,x+y)\bigr](t)
	&=
	\sum_{j,k\ge1}
	r_j^{\lambda,\delta}(x)\otimes
	r_k^{\lambda,\delta}(x+y)
	\,[W_j,W_k](t)=
	t\sum_{j\ge1}
	r_j^{\lambda,\delta}(x)\otimes
	r_j^{\lambda,\delta}(x+y)\\
	&:=
	t\,C^\delta(x,x+y).
\end{aligned}
\]
Integrating \eqref{eq:tensor-product-rule-new} in $x$, substituting \eqref{eq:w-mollified}, using the self-adjointness of $K_\kappa$ and the identity $K_\kappa w^\delta=u^\delta$, and then integrating by parts, we obtain the following matrix-valued SDE:
\begin{align}
 &d\fint_{\T_\lambda^2}w^\delta(t,x)\otimes w^\delta(t,x+y)\,dx\notag\\
 &\quad=
 \sum_{j=1}^2\partial_{y_j}\fint_{\T_\lambda^2}
 \Bigl[(u^{j}u)^\delta(t,x)\otimes u^\delta(t,x+y)
 -u^\delta(t,x)\otimes(u^{j}u)^\delta(t,x+y)\Bigr]dx\,dt\notag\\
 &\qquad+2\nu\Delta_y\fint_{\T_\lambda^2}
 w^\delta(t,x)\otimes w^\delta(t,x+y)\,dx\,dt\notag\\
 &\qquad-2\alpha\fint_{\T_\lambda^2}
 (\Lambda^{-\gamma}w)^\delta(t,x)\otimes
 (\Lambda^{-\gamma}w)^\delta(t,x+y)\,dx\,dt\notag\\
 &\qquad+
 \left[
 \nabla_y\fint_{\T_\lambda^2}p^\delta(t,x)u^\delta(t,x+y)\,dx
 -\nabla_y^\top\fint_{\T_\lambda^2}u^\delta(t,x)p^\delta(t,x+y)\,dx
 \right]dt\notag\\
 &\qquad+
 \sum_{j\ge1}\fint_{\T_\lambda^2}
 r_j^{\lambda,\delta}(x)\otimes r_j^{\lambda,\delta}(x+y)\,dx\,dt\notag\\
 &\qquad+
 \sum_{j\ge1}\fint_{\T_\lambda^2}
 \Bigl[r_j^{\lambda,\delta}(x)\otimes w^\delta(t,x+y)
 +w^\delta(t,x)\otimes r_j^{\lambda,\delta}(x+y)\Bigr]dx\,dW_j(t).
 \label{eq:tensor-two-point-sde-new}
\end{align}
Here $\nabla_y^\top$ denotes the transpose of $\nabla_y$, that is,
$(\nabla_y^\top v)_{ij}=(\nabla_yv)_{ji}=\partial_{y_j}v^{i}$.
Integrating in time over $[0,T]$, taking expectations, pairing with the test function \eqref{eq:radial-test}, and integrating by parts, we deduce that
\begin{align}\label{eq:tensor-time-new}
&\int_{\R^2}\eta(y):\Gamma^\delta(T,y)\,dy
 -\int_{\R^2}\eta(y):\Gamma^\delta(0,y)\,dy\notag\\
 &=-\frac12\sum_{j=1}^2\int_0^T\!\!\int_{\R^2}
 \partial_j\eta(y):D^{j,\delta}(t,y)\,dy\,dt+2\nu\int_0^T\!\!\int_{\R^2}
 \Delta\eta(y):\Gamma^\delta(t,y)\,dy\,dt\\
 &\quad-2\alpha\int_0^T\!\!\int_{\R^2}
 \eta(y):G^\delta(t,y)\,dy\,dt+\int_0^T\!\!\int_{\R^2}
 \eta(y): P^\delta(t,y)\,dy\,dt
 +2T\int_{\R^2}\eta(y):a^\delta(y)\,dy.\notag
\end{align}
where we have defined the regularized quantities:
\begin{align*}\label{eq:Gamma-delta-new}
\Gamma^\delta(t,y)
:=&\E\fint_{\T_\lambda^2}w^\delta(t,x)\otimes w^\delta(t,x+y)\,dx, \ \
 G^\delta(t,y):=\E\fint_{\T_\lambda^2}(\Lambda^{-\gamma}w)^\delta(t,x)
 \otimes(\Lambda^{-\gamma}w)^\delta(t,x+y)\,dx,\\
&D^{j,\delta}(t,y)
:=2\E\fint_{\T_\lambda^2}
 \Bigl[(u^{j}u)^\delta(t,x)\otimes u^\delta(t,x+y)
 -u^\delta(t,x)\otimes(u^{j}u)^\delta(t,x+y)\Bigr]dx,\\
&P^\delta(t,y):=\E\left[
 \nabla_y\fint_{\T_\lambda^2}p^\delta(t,x)u^\delta(t,x+y)\,dx
 -\nabla_y^\top\fint_{\T_\lambda^2}u^\delta(t,x)p^\delta(t,x+y)\,dx
 \right],
\end{align*}
and
\begin{equation*}\label{eq:a-delta-new}
 a^\delta(y)
 :=\frac12\fint_{\T_\lambda^2}
 C^\delta(x,x+y)\,dx.
\end{equation*}
Next, we want to pass to the limit in \eqref{eq:tensor-time-new} as $\delta\to0$. Before that, we treat the pressure term $P^\delta$. The divergence-free condition on $u^\delta$ and the structure of the isotropic test tensor $\eta$ imply that the pressure contribution vanishes identically, namely,
\begin{equation}\label{eq:P-vanish}
	\int_{\R^2}\eta(y): P^\delta(t,y)\,dy=0.
\end{equation}
In fact, a direct calculation gives
\[
 \diver_y\eta(y)=\diver_y\big(\phi(|y|)I+\varphi(|y|)\widehat y\otimes\widehat y\big)=\Phi(|y|)\widehat y,\ \
\Phi(r)=\phi'(r)+\varphi'(r)+\frac{\varphi(r)}r.
\]
Hence
\[
\begin{aligned}
	\int_{\R^2}\eta(y):P^\delta(t,y)\,dy&=-\E\fint_{\T_\lambda^2}\int_{\R^2}
	\diver_y\eta(y)\cdot
	p^\delta(t,x)
	\bigl(u^\delta(t,x+y)-u^\delta(t,x-y)\bigr)\,dy\,dx\\
	&=-\E\fint_{\T_\lambda^2}\int_{\R^2}
	\Phi(|y|)p^\delta(t,x)
	\bigl(u^\delta(t,x+y)-u^\delta(t,x-y)\bigr)
	\cdot\widehat y\,dy\,dx\\
	&=-\E\fint_{\T_\lambda^2}p^\delta(t,x)\!\!
	\int_0^\infty\!\!\Phi(\ell)\!\!
	\int_{|y|=\ell}
	\bigl(u^\delta(t,x+y)-u^\delta(t,x-y)\bigr)
	\cdot\widehat y\,dS(y)\,d\ell\,dx.
\end{aligned}
\]
By the divergence theorem, we have
\[
\begin{aligned}
	&\int_{|y|=\ell}
	\bigl(u^\delta(t,x+y)-u^\delta(t,x-y)\bigr)
	\cdot\widehat y\,dS(y)=
	2\int_{|y|=\ell}u^\delta(t,x+y)\cdot\widehat y\,dS(y)\\
	&=2\int_{|y|\le\ell}\diver u^\delta(t,x+y)\,dy
	=0,
\end{aligned}
\]
which yields \eqref{eq:P-vanish}.

We now pass to the limit $\delta\to0$.
First, by the dominated convergence theorem, we find that
$C^\delta(x,x+y)\to C(x,x+y)$
as $\delta\to0$, locally uniformly in $x\text{ and }y$. Consequently,
$a^\delta(y)\to a(y)$
locally uniformly in $y$.
 Since, for $t\in[0,T]$, we have
$\mathbb E\|w(t)\|_\lambda^2<\infty,$
and
$\|w^\delta(t)-w(t)\|_\lambda\le C\|w(t)\|_\lambda,
\|w^\delta(t)-w(t)\|_\lambda\to0$
as $\delta\to0$ for almost every $\omega$, then the dominated convergence theorem yields that
$\|w^\delta(t)-w(t)\|_{L^2_{\omega,x}}\to0.$
Thus, for any fixed $t\in[0,T]$ and $y\in\R^2$, we have
\begin{align}
	|\Gamma^\delta(t,y)-\Gamma(t,y)|
	\nonumber
	&=\left|
	\mathbb E\fint_{\T_\lambda^2}
	\Bigl[
	w^\delta\otimes T_yw^\delta-w\otimes T_yw
	\Bigr]\,dx
	\right|\\
	\nonumber
	&=\left|
	\mathbb E\fint_{\T_\lambda^2}
	\Bigl[
	(w^\delta-w)\otimes T_yw^\delta
	+w\otimes T_y(w^\delta-w)
	\Bigr]\,dx
	\right|\\
	\nonumber
	&\lesssim
	\|w^\delta(t)-w(t)\|_{L^2_{\omega,x}}
	\|T_yw^\delta(t)\|_{L^2_{\omega,x}}
	+\|w(t)\|_{L^2_{\omega,x}}
	\|T_y(w^\delta(t)-w(t))\|_{L^2_{\omega,x}}\\
	&\lesssim
	\|w(t)\|_{L^2_{\omega,x}}
	\|w^\delta(t)-w(t)\|_{L^2_{\omega,x}}
	\to0.
\end{align}
By the standard properties of mollification,
$\|w^\delta(t,\omega)-w(t,\omega)\|_\lambda\to0$
for $\mathbb P\otimes dt$-almost every $(\omega,t)\in\Omega\times[0,T]$. Using
$\|w^\delta(t,\omega)\|_\lambda\le \|w(t,\omega)\|_\lambda, \|w\|_{{L^2}_{\omega,t,x}}<\infty,$
 and applying the dominated convergence theorem, we obtain
 $\|w^\delta-w\|_{L^2_{\omega,t,x}}\to0.$
Therefore, we have
\begin{equation}\label{eq:Gamma-convergence-new}
	\begin{aligned}
		\left|
		\int_0^T\int_{\R^2}
		\Delta\eta(y):
		\bigl(\Gamma^\delta(t,y)-\Gamma(t,y)\bigr)\,dy\,dt
		\right|&\lesssim
		\|\Delta\eta\|_{L^\infty}
		\|w^\delta-w\|_{L^2_{\omega,t,x}}
		\left(
		\|w^\delta\|_{L^2_{\omega,t,x}}
		+\|w\|_{L^2_{\omega,t,x}}
		\right)\\
		&\lesssim
		\|\Delta\eta\|_{L^\infty}
		\|w^\delta-w\|_{L^2_{\omega,t,x}}
		\|w\|_{L^2_{\omega,t,x}}
		\to0.
	\end{aligned}
\end{equation}
Similarly, we get
\begin{align}
	\int_0^T\int_{\R^2}
	\eta(y):
	\bigl(G^\delta(t,y)-G(t,y)\bigr)\,dy\,dt
	\to0.
\end{align}
It remains to treat the term involving $D^{j,\delta}$. Since $u\in L^3_{\omega,t,x}$, one has
\begin{equation*}\label{eq:D-mollifier-convergence-new}
	\|u^\delta-u\|_{L^3_{\omega,t,x}}\to0,
	\quad
	\|(u^{j}u)^\delta-u^{j}u\|_{L^{3/2}_{\omega,t,x}}\to0,
	\quad j=1,2.
\end{equation*}
Thus, for each $y\in\R^2$, we conclude that
\begin{align}
\begin{split}
	&\bigl\|
	(u^{j}u)^\delta\otimes T_yu^\delta
	-u^{j}u\otimes T_yu
	\bigr\|_{L^1_{\omega,t,x}}\\
	&\lesssim
	\|(u^{j}u)^\delta-u^{j}u\|_{L^{3/2}_{\omega,t,x}}
	\|T_yu^\delta\|_{L^3_{\omega,t,x}}
	+\|u^{j}u\|_{L^{3/2}_{\omega,t,x}}
	\|T_yu^\delta-T_yu\|_{L^3_{\omega,t,x}}
	\to 0,
	\label{eq:D-first-product-new}
\end{split}
\end{align}
and
\begin{align}\begin{split}
	&\bigl\|
	u^\delta\otimes T_y(u^{j}u)^\delta
	-u\otimes T_y(u^{j}u)
	\bigr\|_{L^1_{\omega,t,x}}\\
	&\lesssim
	\|u^\delta-u\|_{L^3_{\omega,t,x}}
	\|T_y(u^{j}u)^\delta\|_{L^{3/2}_{\omega,t,x}}
	+\|u\|_{L^3_{\omega,t,x}}
	\|T_y(u^{j}u)^\delta-T_y(u^{j}u)\|_{L^{3/2}_{\omega,t,x}}
	\to 0.
	\label{eq:D-second-product-new}
\end{split}
\end{align}
Hence, we obtain
\begin{equation}\label{eq:D-pointwise-limit-new}
	D^{j,\delta}(\cdot,y)\to2\E\fint_{\T_\lambda^2}
	\Bigl[
	u^{j}u(\cdot,x)\otimes u(\cdot,x+y)
	-u(\cdot,x)\otimes u^{j}u(\cdot,x+y)
	\Bigr]\,dx \text{ in } L^1(0,T).
\end{equation}
Using the symmetry of $\eta$ and Lemma 3.4 in \cite{BCPSW2019} (which also holds in two dimensions), the above limit  paired with
$\partial_j\eta$ can be expressed  in terms of the third-order structure functions as follows:
\[
\begin{aligned}
	&2\sum_{j=1}^2\int_{\R^2}\partial_j\eta(y):
	\E\fint_{\T_\lambda^2}
	\Bigl[
	u^{j}u(t,x)\otimes u(t,x+y)
	-u(t,x)\otimes u^{j}u(t,x+y)
	\Bigr]\,dx\,dy\\
	&=
	\sum_{j=1}^2\int_{\R^2}
	\partial_j\eta(y):D^j(t,y)\,dy.
\end{aligned}
\]
Finally, using the uniform bound:
\[
\bigl|
\partial_j\eta(y):D^{j,\delta}(t,y)
\bigr|
\lesssim
\E\|u(t)\|_{L_x^3}^3<\infty,
\]
it follows from the dominated convergence theorem that
\begin{equation}\label{eq:D-test-convergence-new}
	\sum_{j=1}^2\int_0^T\int_{\R^2}
	\partial_j\eta(y):D^{j,\delta}(t,y)\,dy\,dt
	\to
	\sum_{j=1}^2\int_0^T\int_{\R^2}
	\partial_j\eta(y):D^j(t,y)\,dy\,dt.
\end{equation}
Next, we pass to the limit in the term in \eqref{eq:tensor-time-new} involving $D^{j,\delta}$.
Combining the convergence of all the terms above and passing to the limit in \eqref{eq:tensor-time-new} as $\delta\to0$, we obtain
\[
\begin{aligned}
	&\int_{\R^2}\eta(y):
	\bigl(\Gamma(T,y)-\Gamma(0,y)\bigr)\,dy\\
	&\quad=
	-\frac12\sum_{j=1}^2\int_0^T\int_{\R^2}
	\partial_j\eta(y):D^j(t,y)\,dy\,dt
	+2\nu\int_0^T\int_{\R^2}
	\Delta\eta(y):\Gamma(t,y)\,dy\,dt\\
	&\qquad
	-2\alpha\int_0^T\int_{\R^2}
	\eta(y):G(t,y)\,dy\,dt
	+2T\int_{\R^2}\eta(y):a(y)\,dy.
\end{aligned}
\]
By stationarity, $\Gamma(t,y)$ is independent of $t$. Then, the left-hand side therefore vanishes, and the time integrals on the right-hand side can be removed. This completes the proof of Proposition \ref{prop:tensor-khm}.
\end{proof}

We now define the spherically averaged velocity flux structure function by
\begin{equation*}\label{eq:Dbar-def}
 \overline D(\ell)
 :=\E\fint_{\mathbb S^1}\fint_{\T_\lambda^2}
 |\delta_{\ell n}u(x)|^2\,\delta_{\ell n}u(x)\cdot n\,dx\,dn,
\end{equation*}
and the spherically averaged correlation functions by
\begin{align*}
 \overline\Gamma(\ell)
 :=\fint_{\mathbb S^1}\tr\Gamma(\ell n)\,dn,\ \
\overline G(\ell)
 :=\fint_{\mathbb S^1}\tr G(\ell n)\,dn,\ \
 \overline a(\ell)
:=\fint_{\mathbb S^1}\tr a(\ell n)\,dn.
\end{align*}

Taking $\eta(y)=\phi(|y|)I$ in \eqref{eq:tensor-khm}, i.e., $\varphi=0$
in \eqref{eq:radial-test},
and integrating the resulting
radial equation with respect  to $\ell$, we obtain the
following identity.

\begin{lemma}\label{lem:trace-relation}
For each $\ell>0$, the following identity holds:
\begin{equation}\label{eq:trace-radial}
	\begin{aligned}
		\overline D(\ell)
		={}&-2\nu\ell\fint_{|y|\le\ell}
		\Delta\tr\Gamma(y)\,dy
		+2\alpha\ell\fint_{|y|\le\ell}
		\tr G(y)\,dy
		-2\ell\fint_{|y|\le\ell}
		\tr a(y)\,dy\\
		={}&-4\nu\overline\Gamma'(\ell)
		+\frac{4\alpha}{\ell}\int_0^\ell r\overline G(r)\,dr
		-\frac4\ell\int_0^\ell r\overline a(r)\,dr.
	\end{aligned}
\end{equation}
\end{lemma}

Finally, we define the longitudinal third-order structure function:
\begin{equation*}\label{eq:Dpar-def}
 \overline D_\parallel(\ell)
 :=\E\fint_{\mathbb S^1}\fint_{\T_\lambda^2}
 \bigl(\delta_{\ell n}u(x)\cdot n\bigr)^3\,dx\,dn,
\end{equation*}
and the longitudinal correlation functions:
\begin{align*}
 \overline\Gamma_\parallel(\ell)
:=\fint_{\mathbb S^1}(n\otimes n):\Gamma(\ell n)\,dn,\ \
 \overline G_\parallel(\ell)
:=\fint_{\mathbb S^1}(n\otimes n):G(\ell n)\,dn,\ \
 \overline a_\parallel(\ell)
:=\fint_{\mathbb S^1}(n\otimes n):a(\ell n)\,dn.
\end{align*}

Similarly, taking $\eta(y)=\varphi(|y|)\widehat y\otimes\widehat y$ in \eqref{eq:tensor-khm},
i.e., $\phi=0$ in \eqref{eq:radial-test}, using $\diver w=0$, and integrating
the resulting radial equation with respect to $\ell$, we have
the following  result.

\begin{lemma}\label{lem:longitudinal-relation}
For every $\ell>0$, the following identity holds:
\begin{equation}
	\begin{aligned}
		\overline D_\parallel(\ell)
		=&-4\nu\overline\Gamma_\parallel'(\ell)
		+\frac2{\ell^3}\int_0^\ell r^2\overline D(r)\,dr
		+\frac{2\alpha}{\ell}\fint_{|y|\le\ell}
		(y\otimes y):G(y)\,dy-\frac2{\ell}\fint_{|y|\le\ell}
		(y\otimes y):a(y)\,dy\\
		={}&-4\nu\overline\Gamma_\parallel'(\ell)
		+\frac2{\ell^3}\int_0^\ell r^2\overline D(r)\,dr
		+\frac{4\alpha}{\ell^3}\int_0^\ell r^3\overline G_\parallel(r)\,dr
		-\frac4{\ell^3}\int_0^\ell r^3\overline a_\parallel(r)\,dr.
	\end{aligned}
	\label{eq:long-radial}
\end{equation}
\end{lemma}

\section{Direct cascade}\label{sec:direct}

In this section, we prove Theorem \ref{thm:direct}. The proof is divided into three subsections, one for each of the three third-order laws in Theorem \ref{thm:direct}. Unlike the vorticity setting for the two-dimensional Navier--Stokes equations in \cite{BCPSW2020}, the quadratic quantity associated with potential vorticity contains both total enstrophy and an energy component. We therefore first prove \eqref{eq:direct-u}, then exploit the cancellation between the potential-vorticity KHM relation and the velocity trace relation to prove \eqref{eq:direct-q}, and finally use the conclusions of the first two steps to establish \eqref{eq:direct-long}.

\subsection{Proof of \eqref{eq:direct-u}}\label{subsec:direct-u}

We begin with Lemma \ref{lem:trace-relation}. Dividing \eqref{eq:trace-radial} by $\ell^3$, we obtain
\begin{equation}\label{eq:direct-u-start-new}
 \frac{\overline D(\ell)}{\ell^3}
 =-\frac{4\nu}{\ell^3}\overline\Gamma'(\ell)
 +\frac{4\alpha}{\ell^4}\int_0^\ell r\overline G(r)\,dr
 -\frac4{\ell^4}\int_0^\ell r\overline a(r)\,dr.
\end{equation}
We estimate the terms on the right-hand side separately. The second term does not tend to zero on its own; instead, it cancels the leading contribution of the third term. This cancellation leaves a constant term that yields the desired third-order velocity flux.

We first prove that, as $\ell\to0$, it holds
\begin{equation}\label{eq:direct-force-claim-new}
 \frac4{\ell^4}\int_0^\ell r\overline a(r)\,dr
 =\frac{2\varepsilon}{\ell^2}-\frac\eta4+o_{\ell\to0}(1).
\end{equation}
By the definition, we have
\[
 \overline a(r)
 =\frac12\sum_j\fint_{\mathbb S^1}\fint_{\T_\lambda^2}
 r_j^\lambda(x)\cdot r_j^\lambda(x+rn)\,dx\,dn.
\]
Taylor expansion of $r_j^\lambda(x+rn)$ at $r=0$ gives
\begin{align*}
 r_j^\lambda(x+rn)
 ={}&r_j^\lambda(x)
 +r\sum_i n_i\partial_i r_j^\lambda(x)
 +\frac{r^2}{2}\sum_{i,m}n_in_m\partial_m\partial_i r_j^\lambda(x)
 +o(r^2).
 \label{eq:force-taylor-new}
\end{align*}
Here the notation $o$ means that if $\lim_{\ell\to0}
\left|
\frac{f(\ell)}{g(\ell)}
\right|
=0,$
then
$f(\ell)=o\big(g(\ell)\big).$
For each $i$ and $j$, we have
\[
\fint_{\T_\lambda^2}
r_j^\lambda(x)\cdot\partial_i r_j^\lambda(x)\,dx
=
\frac12\fint_{\T_\lambda^2}
\partial_i|r_j^\lambda(x)|^2\,dx
=0.
\]
It follows that
\begin{align*}
	\fint_{\T_\lambda^2}
	r_j^\lambda(x)\cdot r_j^\lambda(x+rn)\,dx&=
	\fint_{\T_\lambda^2}
	\left(
	|r_j^\lambda(x)|^2
	+\frac{r^2}{2}\sum_{i,m}n_in_m\,
	r_j^\lambda(x)\cdot
	\partial_m\partial_i r_j^\lambda(x)
	\right)\,dx
	+\mathcal{O}(r^3)
	\notag\\
	&=\fint_{\T_\lambda^2}
	\left(
	|r_j^\lambda(x)|^2
	-\frac{r^2}{2}\sum_{i,m}n_in_m\,
	\partial_m r_j^\lambda(x)\cdot
	\partial_i r_j^\lambda(x)
	\right)\,dx
	+\mathcal{O}(r^3).
	\label{eq:force-taylor-integrated-new}
\end{align*}
By assumption \eqref{eq:noise-high} and the fixed energy injection rate, summing the remainder over $j$ still gives a bound, uniform in $\lambda$, of order $\mathcal{O}(r^3)$.
Since
\begin{equation}\label{eq:second-sphere-moment-new}
	\fint_{\mathbb S^1}n_in_m\,dn
	=\frac12\delta_{im},
\end{equation}
using the definitions of $\varepsilon$ and $\eta$, we obtain
\begin{align*}
	\overline a(r)
	&=
	\frac12\sum_{j\ge1}\|r_j^\lambda\|_\lambda^2
	-\frac{r^2}{4}
	\sum_{j\ge1}\sum_{i,m}
	\left(\fint_{\mathbb S^1}n_in_m\,dn\right)
	\fint_{\T_\lambda^2}
	\partial_m r_j^\lambda\cdot
	\partial_i r_j^\lambda\,dx
	+\mathcal{O}(r^3)
	\notag\\
	&=
	\frac12\sum_{j\ge1}\|r_j^\lambda\|_\lambda^2
	-\frac{r^2}{8}
	\sum_{j\ge1}\|\nabla r_j^\lambda\|_\lambda^2
	+\mathcal{O}(r^3)\\
	&=\varepsilon-\frac{\eta}{4}r^2+\mathcal{O}(r^3).
	\label{eq:a-small-expanded-new}
\end{align*}
Multiplying the above identity by $r$ and integrating the result gives \eqref{eq:direct-force-claim-new}.

For the damping term, we prove that
\begin{equation}\label{eq:direct-drag-limit-new}
	\lim_{\ell_I\to0}\limsup_{\nu,\alpha\to0}
	\sup_{\ell\in[\ell_\nu,\ell_I]}
	\left|
	\frac{4\alpha}{\ell^4}\int_0^\ell r\overline G(r)\,dr
	-\frac{2\varepsilon}{\ell^2}
	\right|
	=0.
\end{equation}
Observe that
\begin{align}
	\frac{4\alpha}{\ell^4}\int_0^\ell r\overline G(r)\,dr
	={}&
	\frac{4\alpha}{\ell^4}\int_0^\ell
	r\bigl(\overline G(r)-\overline G(0)\bigr)\,dr
	+\frac{2\alpha}{\ell^2}\overline G(0).
	\label{eq:drag-split-new}
\end{align}
Combining
$\overline G(0)
=
\E\|\Lambda^{-\gamma}w\|_\lambda^2$
with the energy balance \eqref{eq:balance-E-intro} gives
\begin{equation}\label{eq:G0-balance-new}
	\alpha\overline G(0)
	=
	\varepsilon-\nu\E\|\nabla w\|_\lambda^2.
\end{equation}
By the choice of $\ell_\nu$ in \eqref{eq:direct-scale}, we get
\begin{equation}\label{eq:G0-asymptotic-new}
	\alpha\overline G(0)
	=
	\varepsilon+o_{\nu\to0}(\ell_\nu^2).
\end{equation}
Moreover, the definition of $\overline G$ yields that
\begin{equation}\label{eq:G-prime-new}
	\overline G'(\ell)
	=
	\E\fint_{\mathbb S^1}\fint_{\T_\lambda^2}
	\sum_{i,j}
	n_i\,
	\partial_{x_i}\Lambda^{-\gamma}w_j(x+\ell n)\,
	\Lambda^{-\gamma}w_j(x)
	\,dx\,dn.
\end{equation}
Hence
$\overline G'(0)=0.$ Differentiating once more with respect to $\ell$ and integrating by parts, we find
\begin{align}\begin{split}
	\overline G''(\ell)
	&=
	\E\fint_{\mathbb S^1}\fint_{\T_\lambda^2}
	\sum_{i,m,j}
	n_i n_m\,
	\partial_{x_m}\partial_{x_i}
	\Lambda^{-\gamma}w_j(x+\ell n)\,
	\Lambda^{-\gamma}w_j(x)
	\,dx\,dn\\
	&=
	-\E\fint_{\mathbb S^1}\fint_{\T_\lambda^2}
	\sum_{i,m,j}
	n_i n_m\,
	\partial_{x_i}\Lambda^{-\gamma}w_j(x+\ell n)\,
	\partial_{x_m}\Lambda^{-\gamma}w_j(x)
	\,dx\,dn.
	\label{eq:G-second-new}
\end{split}
\end{align}
Employing the Cauchy--Schwarz inequality, one has
\begin{equation*}\label{eq:G-second-bound-new}
	\sup_{\ell\in[0,1)}
	|\overline G''(\ell)|
	\lesssim
	\E\|\Lambda^{1-\gamma}w\|_\lambda^2.
\end{equation*}
It follows from Taylor's formula that
\begin{equation*}\label{eq:G-small-diff-new}
	|\overline G(r)-\overline G(0)|
	\lesssim
	r^2\E\|\Lambda^{1-\gamma}w\|_\lambda^2.
\end{equation*}
Consequently, we obtain
\begin{align}
	\left|
	\frac{4\alpha}{\ell^4}
	\int_0^\ell
	r\bigl(\overline G(r)-\overline G(0)\bigr)\,dr
	\right|
	\lesssim
	\alpha\E\|\Lambda^{1-\gamma}w\|_\lambda^2.
	\label{eq:G-small-integral-new}
\end{align}
Substituting \eqref{eq:G0-asymptotic-new} and
\eqref{eq:G-small-integral-new} into
\eqref{eq:drag-split-new} and invoking the weak anomalous dissipation assumption \eqref{eq:wad-Z}, we get
\eqref{eq:direct-drag-limit-new}.

Finally, we consider the first term in \eqref{eq:direct-u-start-new}.
By the definition of $\overline\Gamma$, one deduces that
\[
\overline\Gamma'(\ell)
=
\E\fint_{\mathbb S^1}\fint_{\T_\lambda^2}
\sum_{i,j}
n_i\,w_j(x)\,
\partial_{x_i}w_j(x+\ell n)\,dx\,dn.
\]
Thus $\overline\Gamma'(0)=0$. Differentiating once more with respect to $\ell$, we obtain
\[
\overline\Gamma''(\ell)
=
-\E\fint_{\mathbb S^1}\fint_{\T_\lambda^2}
\sum_{i,m,j}
n_i n_m\,
\partial_{x_m}w_j(x)\,
\partial_{x_i}w_j(x+\ell n)\,dx\,dn.
\]
Applying the Cauchy--Schwarz inequality gives
\[
\sup_{\ell\in[0,1)}
|\overline\Gamma''(\ell)|
\lesssim
\E\|\nabla w\|_\lambda^2.
\]
It follows that
\[
|\overline\Gamma'(\ell)|
\lesssim
\ell\,\E\|\nabla w\|_\lambda^2.
\]
Hence \eqref{eq:direct-scale} implies
\begin{equation}\label{eq:direct-viscous-new}
	\limsup_{\nu,\alpha\to0}
	\sup_{\ell\in[\ell_\nu,\ell_I]}
	\frac{4\nu}{\ell^3}
	|\overline\Gamma'(\ell)|
	=0.
\end{equation}
Substituting \eqref{eq:direct-force-claim-new}, \eqref{eq:direct-drag-limit-new}, and
\eqref{eq:direct-viscous-new} back into \eqref{eq:direct-u-start-new}, we obtain, for all $0<\ell<1$,
\begin{equation}\label{eq:direct-u-quantitative-new}
	\left|
	\frac{\overline D(\ell)}{\ell^3}-\frac{\eta}{4}
	\right|
	\lesssim
	\frac{\nu}{\ell^2}\E\|\nabla w\|_\lambda^2
	+
	\alpha\E\|\Lambda^{1-\gamma}w\|_\lambda^2
	+o_{\ell\to0}(1).
\end{equation}
From \eqref{eq:direct-scale} and the weak anomalous dissipation  \eqref{eq:wad-Z}, we can find that \eqref{eq:direct-u} holds.\qed

\subsection{Proof of \eqref{eq:direct-q}}\label{subsec:direct-q}

Unlike the proof of Theorem 1.6 in \cite{BCPSW2019} and the proof of the direct cascade for the two-dimensional Navier--Stokes equations in \cite{BCPSW2020}, the argument here must account for the energy contribution in the potential enstrophy balance \eqref{eq:balance-q} for the CHM model. Thus \eqref{eq:direct-q} cannot be deduced from the potential-vorticity KHM relation alone. Rather than starting solely from Lemma \ref{lem:scalar-radial}, we subtract from \eqref{eq:scalar-radial} the identity \eqref{eq:trace-radial} multiplied by $\kappa^2$. Then, Lemma \ref{lem:two-point-fourier}  gives
\begin{align}\label{eq:1.33a-KHM}
\begin{split}
	\frac{\overline{\mathfrak D}(\ell)-\kappa^2\overline D(\ell)}\ell
	={}&-\frac{4\nu}\ell\frac{d}{d\ell}
	\fint_{\mathbb S^1}\E\fint_{\T_\lambda^2}
	\nabla w(x):\nabla w(x+\ell n)\,dx\,dn\\
	&+\frac{4\alpha}{\ell^2}\int_0^\ell r
	\fint_{\mathbb S^1}\E\fint_{\T_\lambda^2}
	\Lambda^{1-\gamma}w(x)\cdot\Lambda^{1-\gamma}w(x+rn)\,dx\,dn\,dr\\
	&-\frac4{\ell^2}\int_0^\ell r\,
	\frac12\sum_j\fint_{\mathbb S^1}\fint_{\T_\lambda^2}
	\nabla r_j^\lambda(x):\nabla r_j^\lambda(x+rn)\,dx\,dn\,dr.
\end{split}
\end{align}

We treat the three terms on the right-hand side in turn. We will show that the first two tend to zero uniformly over the direct-cascade inertial range, whereas, as $\ell\to0$, the last tends to $-2\eta$. The already established law \eqref{eq:direct-u} will then yield \eqref{eq:direct-q}.

For the first term, integration by parts and the Cauchy--Schwarz inequality give
\begin{align*}
 \nu\left|\frac{d}{d\ell}
 \fint_{\mathbb S^1}\E\fint_{\T_\lambda^2}
 \nabla w(x):\nabla w(x+\ell n)\,dx\,dn\right|\lesssim
 \bigl(\nu\E\|\nabla w\|_\lambda^2\bigr)^{1/2}
 \bigl(\nu\E\|\Delta w\|_\lambda^2\bigr)^{1/2}\lesssim\eta^{1/2}
 \bigl(\nu\E\|\nabla w\|_\lambda^2\bigr)^{1/2}.
 \label{eq:direct-q-viscous-new}
\end{align*}
By assumption \eqref{eq:wad-E}, we obtain
\begin{equation}\label{1.33a--1vanish}
	\sup_{\ell\in[\ell_\nu,1)}
	\frac{4\nu}{\ell}
	\left|
	\frac{d}{d\ell}
	\fint_{\mathbb S^1}\E\fint_{\T_\lambda^2}
	\nabla w(x):\nabla w(x+\ell n)\,dx\,dn
	\right|
	\lesssim\frac{\sqrt\eta}{\ell_\nu}
	\bigl(\nu\E\|\nabla w\|_\lambda^2\bigr)^{1/2}\to 0.
\end{equation}

For the second term, we have
\begin{equation}\label{eq:direct-q-damping}
	\left|\frac{4\alpha}{\ell^2}\int_0^\ell r
	\fint_{\mathbb S^1}\E\fint_{\T_\lambda^2}
	\Lambda^{1-\gamma}w(x)\cdot\Lambda^{1-\gamma}w(x+rn)\,dx\,dn\,dr\right|
	\lesssim\alpha\E\|\Lambda^{1-\gamma}w\|_\lambda^2.
\end{equation}
Thus assumption \eqref{eq:wad-Z} implies that this term tends to zero uniformly in $\nu\in(0,1)$.

For the last term, we prove that
\begin{equation}\label{eq:direct-q-force-new}
	\lim_{\ell_I\to0}\sup_{0<\ell<\ell_I}
	\left|
	\frac4{\ell^2}\int_0^\ell r\,
	\frac12\sum_j\fint_{\mathbb S^1}\fint_{\T_\lambda^2}
	\nabla r_j^\lambda(x):\nabla r_j^\lambda(x+rn)\,dx\,dn\,dr
	-2\eta
	\right|=0.
\end{equation}
First, assumption \eqref{eq:noise-high} gives
\[
\begin{aligned}
	\sum_j
	\|\nabla r_j^\lambda(\cdot+rn)-\nabla r_j^\lambda\|_\lambda^2&\lesssim
	r^2\sum_j\|\nabla^2r_j^\lambda\|_\lambda^2=
	r^2\sum_j\|\Lambda^2r_j^\lambda\|_\lambda^2\lesssim
	r^2\sum_j
	\|\Lambda r_j^\lambda\|_\lambda
	\|\Lambda^3r_j^\lambda\|_\lambda\\
	&\lesssim
	r^2
	\left(\sum_j\|\Lambda r_j^\lambda\|_\lambda^2\right)^{1/2}
	\left(\sum_j\|\Lambda^3r_j^\lambda\|_\lambda^2\right)^{1/2}
	\lesssim r^2.
\end{aligned}
\]
It follows that
\[
\begin{aligned}
	&\left|
	\frac12\sum_j\fint_{\mathbb S^1}\fint_{\T_\lambda^2}
	\nabla r_j^\lambda(x):
	\bigl(\nabla r_j^\lambda(x+rn)-\nabla r_j^\lambda(x)\bigr)\,dx\,dn
	\right|\\
	&\lesssim
	\left(\sum_j\|\nabla r_j^\lambda\|_\lambda^2\right)^{1/2}
	\left(
	\sum_j
	\|\nabla r_j^\lambda(\cdot+rn)-\nabla r_j^\lambda\|_\lambda^2
	\right)^{1/2}
	\lesssim r.
\end{aligned}
\]
Integrating this bound in $r$, we get
\[
\begin{aligned}
	&\left|
	\frac4{\ell^2}\int_0^\ell r\,
	\frac12\sum_j\fint_{\mathbb S^1}\fint_{\T_\lambda^2}
	\nabla r_j^\lambda(x):\nabla r_j^\lambda(x+rn)\,dx\,dn\,dr
	-2\eta
	\right|\\
	&=
	\left|
	\frac4{\ell^2}\int_0^\ell r
	\left[
	\frac12\sum_j\fint_{\mathbb S^1}\fint_{\T_\lambda^2}
	\nabla r_j^\lambda(x):\nabla r_j^\lambda(x+rn)\,dx\,dn
	-\eta
	\right]dr
	\right|\\
	&\lesssim
	\frac1{\ell^2}\int_0^\ell r^2\,dr
	\lesssim\ell.
\end{aligned}
\]
This proves \eqref{eq:direct-q-force-new}.
Combining \eqref{1.33a--1vanish}, \eqref{eq:direct-q-damping}, and \eqref{eq:direct-q-force-new}, we obtain
\begin{equation}\label{eq:direct-q-minus-energy-limit-new}
	\lim_{\ell_I\to0}\limsup_{\nu,\alpha\to0}
	\sup_{\ell\in[\ell_\nu,\ell_I]}
	\left|\frac{\overline{\mathfrak D}(\ell)-\kappa^2\overline D(\ell)}\ell+2\eta\right|=0.
\end{equation}
By \eqref{eq:direct-u}, the term
$\kappa^2\overline D(\ell)/\ell$ vanishes uniformly
over the direct inertial range:
\[
\begin{aligned}
	\lim_{\ell_I\to0}\limsup_{\nu,\alpha\to0}
	\sup_{\ell\in[\ell_\nu,\ell_I]}
	\left|\frac{\kappa^2\overline D(\ell)}{\ell}\right|\le
	\kappa^2\lim_{\ell_I\to0}
	\left(
	\ell_I^2
	\limsup_{\nu,\alpha\to0}
	\sup_{\ell\in[\ell_\nu,\ell_I]}
	\left|
	\frac{\overline D(\ell)}{\ell^3}-\frac{\eta}{4}
	\right|
	+\frac{\eta}{4}\ell_I^2
	\right)
	=0.
\end{aligned}
\]
Combining this with \eqref{eq:direct-q-minus-energy-limit-new}
proves \eqref{eq:direct-q}.\qed
\subsection{Proof of \eqref{eq:direct-long}}\label{subsec:direct-long}

We use \eqref{eq:direct-u} to prove \eqref{eq:direct-long}. Lemma \ref{lem:longitudinal-relation} gives
\begin{equation}\label{eq:direct-long-start-new}
\begin{aligned}
 \frac{\overline D_\parallel(\ell)}{\ell^3}
 ={}&-\frac{4\nu}{\ell^3}\overline\Gamma_\parallel'(\ell)
 +\frac2{\ell^6}\int_0^\ell r^2\overline D(r)\,dr
 +\frac{4\alpha}{\ell^6}\int_0^\ell r^3\overline G_\parallel(r)\,dr-\frac4{\ell^6}\int_0^\ell r^3\overline a_\parallel(r)\,dr.
\end{aligned}
\end{equation}
We now treat the four terms on the right-hand side of \eqref{eq:direct-long-start-new}, respectively.
For the first term, we prove that
\begin{equation}\label{eq:direct-long-viscous-limit-new}
	\lim_{\ell_I\to0}\limsup_{\nu,\alpha\to0}
	\sup_{\ell\in[\ell_\nu,\ell_I]}
	\left|
	\frac{4\nu}{\ell^3}\overline\Gamma_\parallel'(\ell)
	\right|=0.
\end{equation}
Observe that
\[
\overline\Gamma_\parallel'(\ell)
=
\sum_{i,j,k}
\E\fint_{\mathbb S^1}\fint_{\T_\lambda^2}
n_i
\bigl(w_i(x)-w_i(x+\ell n)\bigr)
n_j n_k\partial_k w_j(x+\ell n)\,dx\,dn.
\]
By the Cauchy--Schwarz inequality, we have
\[
\left|\overline\Gamma_\parallel'(\ell)\right|
\lesssim
\ell\,\E\|\nabla w\|_\lambda^2.
\]
Hence
\begin{equation}\label{eq:direct-long-viscous-new}
	\frac{4\nu}{\ell^3}
	\left|\overline\Gamma_\parallel'(\ell)\right|
	\lesssim
	\frac{\nu\E\|\nabla w\|_\lambda^2}{\ell^2}.
\end{equation}
By \eqref{eq:direct-scale} and the choice of $\ell_\nu$ therein, we obtain \eqref{eq:direct-long-viscous-limit-new}.

For the damping term, we prove that
\begin{equation}\label{eq:direct-long-drag-limit-new}
	\lim_{\ell_I\to0}\limsup_{\nu,\alpha\to0}
	\sup_{\ell\in[\ell_\nu,\ell_I]}
	\left|
	\frac{4\alpha}{\ell^6}\int_0^\ell r^3
	\overline G_\parallel(r)\,dr
	-\frac{\varepsilon}{2\ell^2}
	\right|=0.
\end{equation}
First, observe that
\[
\begin{aligned}
	\frac{4\alpha}{\ell^6}\int_0^\ell r^3
	\overline G_\parallel(r)\,dr
	={}&
	\frac{4\alpha}{\ell^6}\int_0^\ell r^3
	\bigl(\overline G_\parallel(r)-\overline G_\parallel(0)\bigr)\,dr
	+\frac{\alpha}{\ell^2}\overline G_\parallel(0).
\end{aligned}
\]
The energy balance \eqref{eq:balance-E-intro} gives
\begin{equation}\label{eq:Gpar0-new}
	\alpha\overline G_\parallel(0)
	=
	\frac12\alpha\E\|\Lambda^{-\gamma}w\|_\lambda^2
	=
	\frac{\varepsilon}{2}
	-\frac{\nu}{2}\E\|\nabla w\|_\lambda^2.
\end{equation}
By the definition of $\overline G_\parallel(\ell)$, we get
\[
\overline G_\parallel'(\ell)
=
\sum_{i,j,k=1}^2
\E\fint_{\mathbb S^1}\fint_{\T_\lambda^2}
n_i n_j n_k\,
\Lambda^{-\gamma}w_i(x)\,
\partial_k\Lambda^{-\gamma}w_j(x+\ell n)\,dx\,dn.
\]
Hence $\overline G_\parallel'(0)=0$. Taking the second derivative with respect to $\ell$ and integrating by parts, we obtain
\[
\overline G_\parallel''(\ell)
=
-\sum_{i,j,k,m}
\E\fint_{\mathbb S^1}\fint_{\T_\lambda^2}
n_i n_j n_k n_m\,
\partial_m\Lambda^{-\gamma}w_i(x)\,
\partial_k\Lambda^{-\gamma}w_j(x+\ell n)\,dx\,dn.
\]
It follows that
\[
\sup_{\ell\in[0,1)}
\left|\overline G_\parallel''(\ell)\right|
\lesssim
\E\|\Lambda^{1-\gamma}w\|_\lambda^2.
\]
Since $\overline G_\parallel'(0)=0$,
Taylor's formula implies that
\begin{equation}\label{eq:Gpar-small-diff-new}
	\left|
	\overline G_\parallel(r)-\overline G_\parallel(0)
	\right|
	\lesssim
	r^2\E\|\Lambda^{1-\gamma}w\|_\lambda^2.
\end{equation}
Consequently, we get
\[
\begin{aligned}
	\left|
	\frac{4\alpha}{\ell^6}\int_0^\ell r^3
	\bigl(\overline G_\parallel(r)-\overline G_\parallel(0)\bigr)\,dr
	\right|\lesssim
	\frac{\alpha}{\ell^6}\int_0^\ell r^5\,dr\,
	\E\|\Lambda^{1-\gamma}w\|_\lambda^2
	\lesssim
	\alpha\E\|\Lambda^{1-\gamma}w\|_\lambda^2.
\end{aligned}
\]
We thus obtain
\[
\begin{aligned}
	\left|
	\frac{4\alpha}{\ell^6}\int_0^\ell r^3
	\overline G_\parallel(r)\,dr
	-\frac{\varepsilon}{2\ell^2}
	\right|
	\lesssim
	\frac{\nu\E\|\nabla w\|_\lambda^2}{\ell^2}
	+
	\alpha\E\|\Lambda^{1-\gamma}w\|_\lambda^2.
\end{aligned}
\]
 The first term tends to zero uniformly by \eqref{eq:direct-scale}, and the second tends to zero by the weak anomalous dissipation condition \eqref{eq:wad-Z}. This proves \eqref{eq:direct-long-drag-limit-new}.

We next treat the second term and prove that
\begin{equation}\label{eq:direct-long-D-limit-new}
	\lim_{\ell_I\to0}\limsup_{\nu,\alpha\to0}
	\sup_{\ell\in[\ell_\nu,\ell_I]}
	\left|
	\frac2{\ell^6}\int_0^\ell r^2\overline D(r)\,dr
	-\frac{\eta}{12}
	\right|=0.
\end{equation}
By \eqref{eq:direct-u-quantitative-new}, for all $0<\ell<1$, we have
\[
	\left|
\frac{\overline D(\ell)}{\ell^3}-\frac{\eta}{4}
\right|
\lesssim
\frac{\nu}{\ell^2}\E\|\nabla w\|_\lambda^2
+
\alpha\E\|\Lambda^{1-\gamma}w\|_\lambda^2
+o_{\ell\to0}(1).
\]
It follows that
\[
\begin{aligned}
	&\left|
	\frac2{\ell^6}\int_0^\ell r^2\overline D(r)\,dr
	-\frac{\eta}{12}
	\right|=
	\left|
	\frac2{\ell^6}\int_0^\ell r^2
	\left(
	\overline D(r)-\frac{\eta}{4}r^3
	\right)\,dr
	\right|\\
	&\quad\lesssim
	\frac{\nu\E\|\nabla w\|_\lambda^2}{\ell^6}
	\int_0^\ell r^3\,dr
	+
	\frac{\alpha\E\|\Lambda^{1-\gamma}w\|_\lambda^2}{\ell^6}
	\int_0^\ell r^5\,dr
	+
	\frac{1}{\ell^6}\int_0^\ell r^6\,dr\\
	&\quad\lesssim
	\frac{\nu\E\|\nabla w\|_\lambda^2}{\ell^2}
	+
	\alpha\E\|\Lambda^{1-\gamma}w\|_\lambda^2
	+
	\ell.
\end{aligned}
\]
Invoking \eqref{eq:direct-scale} and the weak anomalous dissipation condition \eqref{eq:wad-Z}, we obtain \eqref{eq:direct-long-D-limit-new}.

Finally, we consider the forcing term. Our aim is to prove that
\begin{equation}\label{eq:direct-long-force-new}
	\frac4{\ell^6}\int_0^\ell r^3\overline a_\parallel(r)\,dr
	=
	\frac{\varepsilon}{2\ell^2}
	-\frac{\eta}{24}
	+o_{\ell\to0}(1),
\end{equation}
where the remainder is uniform in $\lambda$.
By definition, we get
\begin{equation*}\label{eq:apar-def-new}
	\overline a_\parallel(r)
	=
	\frac12\sum_{j\ge1}
	\fint_{\mathbb S^1}\fint_{\T_\lambda^2}
	\bigl(r_j^\lambda(x)\cdot n\bigr)
	\bigl(r_j^\lambda(x+rn)\cdot n\bigr)
	\,dx\,dn.
\end{equation*}
Applying the same Taylor expansion as in Step 1 of Section \ref{subsec:direct-u} to $r_j^\lambda(x+rn)$ at $r=0$ and integrating by parts, we obtain
\begin{align}
	&\fint_{\T_\lambda^2}
	\bigl(r_j^\lambda(x)\cdot n\bigr)
	\bigl(r_j^\lambda(x+rn)\cdot n\bigr)\,dx
	\notag\\
	&=
	\fint_{\T_\lambda^2}
	\bigl(r_j^\lambda(x)\cdot n\bigr)^2\,dx
	-\frac{r^2}{2}
	\sum_{i,m,k,p}
	n_i n_m n_k n_p
	\fint_{\T_\lambda^2}
	\partial_m r_{j,k}^\lambda(x)
	\partial_i r_{j,p}^\lambda(x)\,dx
	+\mathcal{O}(r^3).
	\label{eq:long-force-taylor-new}
\end{align}
We first compute the contribution of the first term in \eqref{eq:long-force-taylor-new}. By \eqref{eq:second-sphere-moment-new}, one has
\begin{align}
	&\frac2{\ell^6}
	\int_0^\ell r^3
	\sum_{j\ge1}
	\fint_{\mathbb S^1}\fint_{\T_\lambda^2}
	\bigl(r_j^\lambda(x)\cdot n\bigr)^2
	\,dx\,dn\,dr=
	\frac1{\ell^6}
	\int_0^\ell r^3
	\sum_{j\ge1}
	\|r_j^\lambda\|_\lambda^2\,dr
	=
	\frac{\varepsilon}{2\ell^2}.
	\label{eq:long-force-leading-new}
\end{align}
Next, we consider the second-order term in \eqref{eq:long-force-taylor-new}. Using the following identity:
\begin{equation}\label{eq:fourth-sphere-moment-new}
	\fint_{\mathbb S^1}
	n_i n_m n_k n_p\,dn
	=
	\frac18
	\bigl(
	\delta_{im}\delta_{kp}
	+\delta_{ik}\delta_{mp}
	+\delta_{ip}\delta_{mk}
	\bigr),
\end{equation}
we obtain
\begin{align*}
\sum_{i,m,k,p}
	\fint_{\mathbb S^1}
	n_i n_m n_k n_p\,dn\,
	\partial_m r_{j,k}^\lambda
	\partial_i r_{j,p}^\lambda=
	\frac18|\nabla r_j^\lambda|^2
	+\frac18
	\sum_{i,k}
	\partial_k r_{j,i}^\lambda
	\partial_i r_{j,k}^\lambda
	+\frac18
	|\diver r_j^\lambda|^2.
	\label{eq:long-force-contraction-new}
\end{align*}
Since $\diver r_j^\lambda=0$, the last term vanishes. Integrating the second term by parts gives
\begin{align*}
	\fint_{\T_\lambda^2}
	\sum_{i,k}
	\partial_k r_{j,i}^\lambda
	\partial_i r_{j,k}^\lambda\,dx
	&=
	-\fint_{\T_\lambda^2}
	\sum_{i,k}
	r_{j,i}^\lambda
	\partial_k\partial_i r_{j,k}^\lambda\,dx=
	-\fint_{\T_\lambda^2}
	\sum_i
	r_{j,i}^\lambda
	\partial_i(\diver r_j^\lambda)\,dx
	=0.
\end{align*}
Thus
\begin{equation*}\label{eq:long-force-contraction-integrated-new}
	\sum_{i,m,k,p}
	\fint_{\mathbb S^1}\fint_{\T_\lambda^2}
	n_i n_m n_k n_p\,
	\partial_m r_{j,k}^\lambda
	\partial_i r_{j,p}^\lambda
	\,dx\,dn
	=
	\frac18
	\|\nabla r_j^\lambda\|_\lambda^2.
\end{equation*}
The contribution of the second-order term is therefore
\begin{align}
	-\frac2{\ell^6}
	\int_0^\ell \frac {r^5}{2}
	\sum_{j\ge1}
	\sum_{i,m,k,p}
	\fint_{\mathbb S^1}\fint_{\T_\lambda^2}
	n_i n_m n_k n_p\,
	\partial_m r_{j,k}^\lambda
	\partial_i r_{j,p}^\lambda
	\,dx\,dn\,dr&=
	-\frac1{8\ell^6}
	\int_0^\ell r^5\,dr
	\sum_{j\ge1}
	\|\nabla r_j^\lambda\|_\lambda^2
	\notag\\
	&=
	-\frac{\eta}{24}.
	\label{eq:long-force-second-new}
\end{align}
Combining \eqref{eq:long-force-leading-new} with
\eqref{eq:long-force-second-new} yields
\eqref{eq:direct-long-force-new}. Substituting \eqref{eq:direct-long-viscous-limit-new}, \eqref{eq:direct-long-drag-limit-new}, \eqref{eq:direct-long-D-limit-new}, and \eqref{eq:direct-long-force-new} into \eqref{eq:direct-long-start-new}, we obtain \eqref{eq:direct-long}.\qed

\section{Inverse cascade}\label{sec:inverse}
In this section, we prove Theorems \ref{thm:inverse} and \ref{thm:large-scale-combined-flux}. The main terms requiring attention are the stochastic forcing and the large-scale damping. In contrast to the direct cascade, the stochastic forcing term vanishes in the large-scale limit, while the large-scale damping term retains the leading contribution. We again start from Lemma \ref{lem:trace-relation} and Lemma \ref{lem:longitudinal-relation}.
\subsection{Proof of Theorem \ref{thm:inverse}} First, we prove \eqref{eq:inverse-u}.
Lemma \ref{lem:trace-relation} gives
\begin{equation}\label{eq:inverse-u-start-new}
 \frac{\overline D(\ell)}\ell
 =-\frac{4\nu}\ell\overline\Gamma'(\ell)
 +\frac{4\alpha}{\ell^2}\int_0^\ell r\overline G(r)\,dr
 -\frac4{\ell^2}\int_0^\ell r\overline a(r)\,dr.
\end{equation}
We estimate the three terms on the right-hand side of \eqref{lem:trace-relation}, respectively.
For the first term on the right-hand side of \eqref{eq:inverse-u-start-new}, the estimate
 $|\overline\Gamma'(\ell)|
\lesssim
\ell\,\E\|\nabla w\|_\lambda^2
$
gives
\begin{equation}\label{eq:inverse-mix-1}
	\left|
	\frac{4\nu}{\ell}\overline\Gamma'(\ell)
	\right|
	\lesssim
	\nu\E\|\nabla w\|_\lambda^2
	\to 0,
\end{equation}
where the convergence follows from the weak anomalous dissipation condition \eqref{eq:wad-E}.

Assumption \ref{ass:noise} and Lemma 2.10 in \cite{BCPSW2020} yield that
\begin{equation}\label{eq:inverse-force-vanish-new}
 \lim_{\ell_I\to\infty}\sup_{\lambda\ge1}
 \sup_{\ell\in(\ell_I,\lambda/2)}
 \left|\frac4{\ell^2}\int_0^\ell r\overline a(r)\,dr\right|=0.
\end{equation}
For the second term,  when \eqref{eq:inverse-scale} holds for $\ell_\alpha$, we prove that
\begin{equation}\label{eq:inverse-drag-claim-new}
 \limsup_{\nu,\alpha\to0}\sup_{1<\ell<\ell_\alpha}
 \left|\frac{4\alpha}{\ell^2}\int_0^\ell r\overline G(r)\,dr-2\varepsilon\right|=0.
\end{equation}
Observe that
\begin{align}
\frac{4\alpha}{\ell^2}\int_0^\ell r\overline G(r)\,dr
=
\frac{4\alpha}{\ell^2}\int_0^\ell
r\bigl(\overline G(r)-\overline G(0)\bigr)\,dr
+
2\alpha\overline G(0).
\label{eq:G-deposit}
\end{align}
We have
\begin{align}
	\left|
	\frac{4\alpha}{\ell^2}
	\int_0^\ell
	r\bigl(\overline G(r)-\overline G(0)\bigr)\,dr
	\right|&=
	\left|
	\frac{4\alpha}{\ell^2}
	\int_0^\ell r
	\fint_{\mathbb S^1}
	\E\fint_{\T_\lambda^2}
	\Lambda^{-\gamma}w(x)\cdot
	\Lambda^{-\gamma}
	\bigl(w(x+rn)-w(x)\bigr)
	\,dx\,dn\,dr
	\right|
	\notag\\
	&\lesssim
	\frac{\alpha}{\ell^2}
	\int_0^\ell r^2\,
	\bigl(\E\|\Lambda^{1-\gamma}w\|_\lambda^2\bigr)^{1/2}
	\bigl(\E\|\Lambda^{-\gamma}w\|_\lambda^2\bigr)^{1/2}
	\,dr
	\notag\\
	&\lesssim
	\ell\,
	\bigl(\alpha\E\|\Lambda^{1-\gamma}w\|_\lambda^2\bigr)^{1/2}
	\bigl(\alpha\E\|\Lambda^{-\gamma}w\|_\lambda^2\bigr)^{1/2}.
	\label{eq:inverse-G-error-new}
\end{align}
The energy balance \eqref{eq:balance-E-intro} gives
\[
\alpha\E\|\Lambda^{-\gamma}w\|_\lambda^2
\le\varepsilon,
\]
and hence
\begin{equation}\label{eq:inverse-G-error2-new}
	\left|
	\frac{4\alpha}{\ell^2}
	\int_0^\ell
	r\bigl(\overline G(r)-\overline G(0)\bigr)\,dr
	\right|
	\lesssim
	\ell\,\varepsilon^{1/2}
	\bigl(\alpha\E\|\Lambda^{1-\gamma}w\|_\lambda^2\bigr)^{1/2}.
\end{equation}
By the weak anomalous dissipation condition \eqref{eq:wad-Z}, we get
\[
\sup_{\nu\in(0,1)}
\alpha\E\|\Lambda^{1-\gamma}w\|_\lambda^2
\to 0,
\quad \alpha\to0.
\]
Therefore, we can choose the damping scale $\ell_\alpha$ so that
\[
1\ll\ell_\alpha
\ll
\min\left\{
\lambda(\alpha),
\left(
\sup_{\nu\in(0,1)}
\alpha\E\|\Lambda^{1-\gamma}w\|_\lambda^2
\right)^{-1/2}
\right\},
\]
and
\[
\ell_\alpha
\left(
\sup_{\nu\in(0,1)}
\alpha\E\|\Lambda^{1-\gamma}w\|_\lambda^2
\right)^{1/2}
\to 0.
\]
Then \eqref{eq:inverse-G-error2-new} yields
\[
\limsup_{\nu,\alpha\to0}
\sup_{1<\ell<\ell_\alpha}
\left|
\frac{4\alpha}{\ell^2}
\int_0^\ell
r\bigl(\overline G(r)-\overline G(0)\bigr)\,dr
\right|
=0.
\]
By the stationary energy balance, we get
\[
\alpha\overline G(0)
=
\alpha\E\|\Lambda^{-\gamma}w\|_\lambda^2
=
\varepsilon-\nu\E\|\nabla w\|_\lambda^2.
\]
Thus \eqref{eq:inverse-drag-claim-new} follows from the weak anomalous dissipation condition \eqref{eq:wad-E} and \eqref{eq:G-deposit}. Finally, combining estimates \eqref{eq:inverse-mix-1} with \eqref{eq:inverse-drag-claim-new}, we obtain
\[
\lim_{\ell_I\to\infty}
\limsup_{\nu,\alpha\to0}
\sup_{\ell\in[\ell_I,\ell_\alpha]}
\left|
\frac{\overline D(\ell)}{\ell}
-2\varepsilon
\right|
=0.
\]
This completes the proof of \eqref{eq:inverse-u}.


Next, we prove \eqref{eq:inverse-long}. It follows from Lemma \ref{lem:longitudinal-relation} that
\begin{equation}\label{eq:inverse-long-start-new}
\begin{aligned}
 \frac{\overline D_\parallel(\ell)}\ell
 ={}&-\frac{4\nu}\ell\overline\Gamma_\parallel'(\ell)
 +\frac2{\ell^4}\int_0^\ell r^2\overline D(r)\,dr+\frac{4\alpha}{\ell^4}\int_0^\ell r^3\overline G_\parallel(r)\,dr-\frac4{\ell^4}\int_0^\ell r^3\overline a_\parallel(r)\,dr.
\end{aligned}
\end{equation}
We deal with the four terms on the right-hand side of \eqref{eq:inverse-long-start-new} in turn.
For the first term on the right-hand side of \eqref{eq:inverse-long-start-new}, we have
\[
|\overline\Gamma_\parallel'(\ell)|
\lesssim
\ell\,\E\|\nabla w\|_\lambda^2,
\]
so \eqref{eq:wad-E} implies
\begin{equation}\label{eq:inverse-long-viscous-new}
	\left|
	\frac{4\nu}{\ell}\overline\Gamma_\parallel'(\ell)
	\right|
	\lesssim
	\nu\E\|\nabla w\|_\lambda^2
	\to 0.
\end{equation}
 Observe that
\begin{align}
	\frac2{\ell^4}\int_0^\ell r^2\overline D(r)\,dr-\varepsilon
	&=
	\frac2{\ell^4}\int_0^\ell
	r^3\left(
	\frac{\overline D(r)}r-2\varepsilon
	\right)\,dr.
	\label{eq:inverse-D-rewrite-new}
\end{align}
Integrating \eqref{eq:inverse-u} with respect to the radial variable therefore gives
\begin{equation}\label{eq:inverse-D-integral-new}
	\lim_{\ell_I\to\infty}
	\limsup_{\nu,\alpha\to0}
	\sup_{\ell\in[\ell_I,\ell_\alpha]}
	\left|
	\frac2{\ell^4}\int_0^\ell r^2\overline D(r)\,dr
	-\varepsilon
	\right|
	=0.
\end{equation}

Recall from \eqref{eq:Gpar0-new} that
\begin{equation*}\label{eq:inverse-Gpar0-new}
 \alpha\overline G_\parallel(0)
 =\frac12\alpha\E\|\Lambda^{-\gamma}w\|_\lambda^2
 =\frac\varepsilon2-\frac\nu2\E\|\nabla w\|_\lambda^2.
\end{equation*}
We write
\begin{align}
 \frac{4\alpha}{\ell^4}\int_0^\ell r^3\overline G_\parallel(r)\,dr
 ={}&\frac{4\alpha}{\ell^4}\int_0^\ell r^3
 \bigl(\overline G_\parallel(r)-\overline G_\parallel(0)\bigr)\,dr
+ \alpha\overline G_\parallel(0).
 \label{eq:inverse-Gpar-split-new}
\end{align}
By the definition of $\overline G_\parallel$, we obtain
\begin{align}
	&\left|
	\frac{4\alpha}{\ell^4}
	\int_0^\ell r^3
	\bigl(\overline G_\parallel(r)-\overline G_\parallel(0)\bigr)\,dr
	\right|
	\notag\\
	&=
	\left|
	\frac{4\alpha}{\ell^4}
	\int_0^\ell r^3
	\fint_{\mathbb S^1}
	\E\fint_{\T_\lambda^2}
	\bigl(\Lambda^{-\gamma}w(x)\cdot n\bigr)
	\bigl(
	\Lambda^{-\gamma}(w(x+rn)-w(x))\cdot n
	\bigr)
	\,dx\,dn\,dr
	\right|
	\notag\\
	&\lesssim
	\frac{\alpha}{\ell^4}
	\int_0^\ell r^4
	\bigl(\E\|\Lambda^{1-\gamma}w\|_\lambda^2\bigr)^{1/2}
	\bigl(\E\|\Lambda^{-\gamma}w\|_\lambda^2\bigr)^{1/2}
	\,dr
	\notag\\
	&\lesssim
	\ell\,
	\bigl(\alpha\E\|\Lambda^{1-\gamma}w\|_\lambda^2\bigr)^{1/2}
	\bigl(\alpha\E\|\Lambda^{-\gamma}w\|_\lambda^2\bigr)^{1/2}.
	\label{eq:inverse-Gpar-error-new}
\end{align}
 Using the energy balance \eqref{eq:balance-E-intro} once more, we have
\[
\alpha\E\|\Lambda^{-\gamma}w\|_\lambda^2
\le\varepsilon,
\]
and consequently
\begin{equation}\label{eq:inverse-Gpar-error2-new}
	\left|
	\frac{4\alpha}{\ell^4}
	\int_0^\ell r^3
	\bigl(\overline G_\parallel(r)-\overline G_\parallel(0)\bigr)\,dr
	\right|
	\lesssim
	\ell\,\varepsilon^{1/2}
	\bigl(\alpha\E\|\Lambda^{1-\gamma}w\|_\lambda^2\bigr)^{1/2}.
\end{equation}
The choice of $\ell_\alpha$ ensures that
\[
\ell_\alpha
\left(
\sup_{\nu\in(0,1)}
\alpha\E\|\Lambda^{1-\gamma}w\|_\lambda^2
\right)^{1/2}
\to 0,
\]
and hence
\[
\limsup_{\nu,\alpha\to0}
\sup_{1<\ell<\ell_\alpha}
\left|
\frac{4\alpha}{\ell^4}
\int_0^\ell r^3
\bigl(\overline G_\parallel(r)-\overline G_\parallel(0)\bigr)\,dr
\right|
=0.
\]
The weak anomalous dissipation condition \eqref{eq:wad-E} and \eqref{eq:inverse-Gpar-split-new} therefore yield that
\begin{equation}\label{eq:inverse-long-drag-new}
 \lim_{\ell_I\to\infty}\limsup_{\nu,\alpha\to0}
 \sup_{\ell\in[\ell_I,\ell_\alpha]}
 \left|\frac{4\alpha}{\ell^4}\int_0^\ell r^3\overline G_\parallel(r)\,dr
 -\frac\varepsilon2\right|=0.
\end{equation}

Since
\[
a(y)
=
\frac12\sum_{j\ge1}
\fint_{\T_\lambda^2}
r_j^\lambda(x)\otimes r_j^\lambda(x+y)\,dx,\quad
\overline a_\parallel(r)
=
\fint_{\mathbb S^1}
(n\otimes n):a(rn)\,dn,
\]
the change to polar coordinates $y=rn$ gives
\begin{align}
	\frac4{\ell^4}\int_0^\ell r^3\overline a_\parallel(r)\,dr=
	\frac4{\ell^4}
	\int_0^\ell r^3
	\fint_{\mathbb S^1}
	(n\otimes n):a(rn)\,dn\,dr=
	\frac{2}{\pi\ell^4}
	\int_{|y|\le\ell}
	(y\otimes y):a(y)\,dy.
	\label{eq:inverse-long-force-disk-new}
\end{align}
By Assumption \ref{ass:noise} and Lemma 2.11 in \cite{BCPSW2020}, we conclude that
\begin{equation}\label{eq:inverse-long-force-new}
 \lim_{\ell_I\to\infty}\sup_{\lambda\ge1}
 \sup_{\ell\in(\ell_I,\lambda/2)}
 \left|\frac4{\ell^4}\int_0^\ell r^3\overline a_\parallel(r)\,dr\right|=0.
\end{equation}
Substituting \eqref{eq:inverse-long-viscous-new}, \eqref{eq:inverse-D-integral-new},
\eqref{eq:inverse-long-drag-new}, and \eqref{eq:inverse-long-force-new} into
\eqref{eq:inverse-long-start-new}, we get \eqref{eq:inverse-long}. This completes the proof of Theorem \ref{thm:inverse}.\qed

\subsection{Proof of Theorem \ref{thm:large-scale-combined-flux}}
\label{subsec:large-scale-q-laws}

We first prove \eqref{eq:large-scale-combined-flux}.
Multiplying both sides of \eqref{eq:1.33a-KHM} by $\ell$, we obtain
\begin{align}
	&\E\fint_{\mathbb S^1}\fint_{\T_\lambda^2}
	\left(
	|\delta_{\ell n}q|^2
	-\kappa^2|\delta_{\ell n}u|^2
	\right)
	(\delta_{\ell n}u\cdot n)\,dx\,dn=
	-4\nu\frac{d}{d\ell}
	\E\fint_{\mathbb S^1}\fint_{\T_\lambda^2}
	\nabla w(x):\nabla w(x+\ell n)\,dx\,dn
	\nonumber\\
	&\quad
	+\frac{4\alpha}{\ell}\int_0^\ell r\,
	\E\fint_{\mathbb S^1}\fint_{\T_\lambda^2}
	\Lambda^{1-\gamma}w(x)\cdot
	\Lambda^{1-\gamma}w(x+rn)\,dx\,dn\,dr
	\nonumber\\
	&\quad
	-\frac4\ell\int_0^\ell r\,
	\frac12\sum_{j\ge1}
	\fint_{\mathbb S^1}\fint_{\T_\lambda^2}
	\nabla r_j^\lambda(x):
	\nabla r_j^\lambda(x+rn)\,dx\,dn\,dr.
	\label{eq:combined-khm-unscaled}
\end{align}
We estimate the three terms on the right-hand side of \eqref{eq:combined-khm-unscaled} in turn,
showing that each tends to zero uniformly in the inverse inertial range.
The previously established velocity flux law \eqref{eq:inverse-u} yield \eqref{eq:inverse-q}.
For the forcing term, we use the Fourier integral estimate from
\cite[Lemma~2.10]{BCPSW2020} to get
\[
\left|
\frac1{\ell^2}
\int_{|y|\le\ell}e^{ik\cdot y}\,dy
\right|
\lesssim
\min\left\{1,(\ell|k|)^{-3/2}\right\},
\quad k\ne0.
\]
Polar coordinates and Parseval's identity give that
\begin{align*}
	&\left|
	\frac4\ell\int_0^\ell r\,
	\frac12\sum_{j\ge1}
	\fint_{\mathbb S^1}\fint_{\T_\lambda^2}
	\nabla r_j^\lambda(x):
	\nabla r_j^\lambda(x+rn)\,dx\,dn\,dr
	\right|\\
&=\frac1{\pi\ell}
	\left|
	\sum_{j\ge1}\int_{|y|\le\ell}
	\fint_{\T_\lambda^2}
	\nabla r_j^\lambda(x):
	\nabla r_j^\lambda(x+y)\,dx\,dy
	\right|\\
	&\quad=
	\frac{\ell}{\pi}
	\left|
	\sum_{j\ge1}
	\sum_{\substack{k\in\mathbb Z_\lambda^2\\k\ne0}}
	|k|^2|\widehat r_j^\lambda(k)|^2
	\left(
	\frac1{\ell^2}
	\int_{|y|\le\ell}e^{ik\cdot y}\,dy
	\right)
	\right|\lesssim
	\ell^{-1/2}
	\sum_{j\ge1}
	\sum_{\substack{k\in\mathbb Z_\lambda^2\\k\ne0}}
	|k|^{1/2}|\widehat r_j^\lambda(k)|^2\\
	&\quad\le
	\ell^{-1/2}
	\left(
	\sum_{j\ge1}
	\sum_{\substack{k\in\mathbb Z_\lambda^2\\k\ne0}}
	|\widehat r_j^\lambda(k)|^2
	\right)^{3/4}
	\left(
	\sum_{j\ge1}
	\sum_{\substack{k\in\mathbb Z_\lambda^2\\k\ne0}}
	|k|^2|\widehat r_j^\lambda(k)|^2
	\right)^{1/4}\\
	&\quad=
	\ell^{-1/2}
	\left(\sum_{j\ge1}\|r_j^\lambda\|_\lambda^2\right)^{3/4}
	\left(\sum_{j\ge1}\|\nabla r_j^\lambda\|_\lambda^2\right)^{1/4}
	\lesssim
	\varepsilon^{3/4}\eta^{1/4}\ell^{-1/2}.
\end{align*}
Since $\varepsilon$ and $\eta$ are independent of $\lambda$,
this estimate is uniform in $\lambda$.
The forcing term therefore tends to zero uniformly in the large-scale limit.

For the viscous term, by the stationary balance \eqref{eq:balance-Z-intro},
the identity
$\|\nabla^2w\|_\lambda^2=\|\Delta w\|_\lambda^2$
on the periodic domain,
and the Cauchy--Schwarz inequality, we have
\begin{align*}
	&4\nu\left|
	\frac{d}{d\ell}
	\E\fint_{\mathbb S^1}\fint_{\T_\lambda^2}
	\nabla w(x):\nabla w(x+\ell n)\,dx\,dn
	\right|\\&=
	4\nu\left|
	\E\fint_{\mathbb S^1}\fint_{\T_\lambda^2}
	\nabla w(x):
	(n\cdot\nabla)\nabla w(x+\ell n)\,dx\,dn
	\right|\\
	&\lesssim
	\left(\nu\E\|\nabla w\|_\lambda^2\right)^{1/2}
	\left(\nu\E\|\nabla^2w\|_\lambda^2\right)^{1/2}\lesssim
	\eta^{1/2}
	\left(\nu\E\|\nabla w\|_\lambda^2\right)^{1/2}.
\end{align*}
Thus the weak anomalous dissipation condition \eqref{eq:wad-E}
ensures that this term tends to zero uniformly
for $\alpha\in(0,1)$ and $\ell>0$.

For the damping term, by the Cauchy--Schwarz inequality, we find that
for $\ell\le\ell_\alpha$, it holds
\begin{align*}
	&\left|
	\frac{4\alpha}{\ell}\int_0^\ell r\,
	\E\fint_{\mathbb S^1}\fint_{\T_\lambda^2}
	\Lambda^{1-\gamma}w(x)\cdot
	\Lambda^{1-\gamma}w(x+rn)\,dx\,dn\,dr
	\right|\le
	\frac{4\alpha}{\ell}\int_0^\ell
	r\,\E\|\Lambda^{1-\gamma}w\|_\lambda^2\,dr\\
	&=
	2\ell\alpha\E\|\Lambda^{1-\gamma}w\|_\lambda^2\le
	\frac2{\ell_\alpha}
	\left(
	\ell_\alpha^2\sup_{\nu\in(0,1)}
	\alpha\E\|\Lambda^{1-\gamma}w\|_\lambda^2
	\right).
\end{align*}
By \eqref{eq:inverse-scale} and the fact that $\ell_\alpha\to\infty$, we deduce that
this term tends to zero uniformly for
$\ell\in[\ell_I,\ell_\alpha]$. Combining the estimates above, for $\ell_I\ge1$
and sufficiently small $\alpha$, we obtain
\begin{align}
\begin{split}
	&\sup_{\ell\in[\ell_I,\ell_\alpha]}
	\left|
	\E\fint_{\mathbb S^1}\fint_{\T_\lambda^2}
	\left(
	|\delta_{\ell n}q|^2
	-\kappa^2|\delta_{\ell n}u|^2
	\right)
	(\delta_{\ell n}u\cdot n)\,dx\,dn
	\right|\\
	&\le
	4\eta^{1/2}
	\left(\nu\E\|\nabla w\|_\lambda^2\right)^{1/2}
	+
	2\ell_\alpha\alpha
	\E\|\Lambda^{1-\gamma}w\|_\lambda^2
	+
	C\varepsilon^{3/4}\eta^{1/4}\ell_I^{-1/2}.
	\label{eq:combined-large-error}
\end{split}
\end{align}
Here $C$ is independent of $\nu,\alpha,\lambda,\ell_I$.
When we first let $\nu,\alpha\to0$,
the first two terms on the right-hand side of \eqref{eq:combined-large-error} vanish
by \eqref{eq:wad-E} and \eqref{eq:inverse-scale}.
Then, letting $\ell_I\to\infty$
yields \eqref{eq:large-scale-combined-flux}.

It remains to prove \eqref{eq:inverse-q}.
Since
\begin{align*}
	\frac1\ell
	\E\fint_{\mathbb S^1}\fint_{\T_\lambda^2}
	|\delta_{\ell n}q|^2
	\delta_{\ell n}u\cdot n\,dx\,dn
	-2\kappa^2\varepsilon&=
	\frac1\ell
	\E\fint_{\mathbb S^1}\fint_{\T_\lambda^2}
	\left(
	|\delta_{\ell n}q|^2
	-\kappa^2|\delta_{\ell n}u|^2
	\right)
	(\delta_{\ell n}u\cdot n)\,dx\,dn\\
	&\quad
	+\kappa^2\left(
	\frac1\ell
	\E\fint_{\mathbb S^1}\fint_{\T_\lambda^2}
	|\delta_{\ell n}u|^2
	\delta_{\ell n}u\cdot n\,dx\,dn
	-2\varepsilon
	\right),
\end{align*}
it follows that
\begin{align*}
	&\sup_{\ell\in[\ell_I,\ell_\alpha]}
	\left|
	\frac1\ell
	\E\fint_{\mathbb S^1}\fint_{\T_\lambda^2}
	|\delta_{\ell n}q|^2
	\delta_{\ell n}u\cdot n\,dx\,dn
	-2\kappa^2\varepsilon
	\right|\\
	&\le
	\frac1{\ell_I}
	\sup_{\ell\in[\ell_I,\ell_\alpha]}
	\left|
	\E\fint_{\mathbb S^1}\fint_{\T_\lambda^2}
	\left(
	|\delta_{\ell n}q|^2
	-\kappa^2|\delta_{\ell n}u|^2
	\right)
	(\delta_{\ell n}u\cdot n)\,dx\,dn
	\right|\\
	&\quad
	+\kappa^2
	\sup_{\ell\in[\ell_I,\ell_\alpha]}
	\left|
	\frac1\ell
	\E\fint_{\mathbb S^1}\fint_{\T_\lambda^2}
	|\delta_{\ell n}u|^2
	\delta_{\ell n}u\cdot n\,dx\,dn
	-2\varepsilon
	\right|.
\end{align*}
Combining \eqref{eq:large-scale-combined-flux}
with the inverse flux law \eqref{eq:inverse-u}
gives \eqref{eq:inverse-q}.
This completes the proof of Theorem \ref{thm:large-scale-combined-flux}.\qed

\section{Obstructions to dual cascade flux laws}\label{sec:necessary}
In this section, we prove the two obstruction results stated above,
beginning with how uniform Besov regularity of the physical vorticity rules out nonzero direct-cascade flux laws.

\subsection{Proof of Theorem \ref{thm:direct-besov-obstruction}}\label{subsec:thm:direct-besov-obstruction}
Since $s\in(0,1)$, the difference characterization of Besov spaces gives
\begin{equation}\label{besov estimate}
	\|\omega\|_{L^3_\lambda}
	\le C\|\omega\|_{B^s_{3,\infty}},
	\quad
	\|\delta_h\omega\|_{L^3_\lambda}
	\le C|h|^s\|\omega\|_{B^s_{3,\infty}},
	\quad 0<|h|\le1.
\end{equation}
From $\omega=\Delta\psi$ and $u=\nabla^\perp\psi$,
we obtain $u=-\nabla^\perp\Lambda^{-2}\omega$.
In particular, we have
\[
\partial_i u^1
=(\partial_i\Lambda^{-1})
(\partial_2\Lambda^{-1})\omega,
\quad
\partial_i u^2
=-(\partial_i\Lambda^{-1})
(\partial_1\Lambda^{-1})\omega,
\quad i=1,2.
\]
By the boundedness of the Riesz transforms on $L^3_\lambda$
and their commutation with spatial translations, we get
\begin{equation}\label{eq:gradient-multiplier-bounds}
	\|\nabla u\|_{L^3_\lambda}
	\le C\|\omega\|_{L^3_\lambda},
	\quad
	\|\delta_h\nabla u\|_{L^3_\lambda}
	\le C\|\delta_h\omega\|_{L^3_\lambda}.
\end{equation}
For $0<\ell\le1$ and $n\in\mathbb S^1$, combining \eqref{eq:gradient-multiplier-bounds} and \eqref{besov estimate}, we obtain
\begin{align}
\begin{split}
	&\left\|
	\frac{\delta_{\ell n}u}{\ell}
	-(\nabla u)n
	\right\|_{L^3_\lambda}
	=
	\left\|
	\int_0^1
	\bigl(\nabla u(\cdot+t\ell n)-\nabla u\bigr)n\,dt
	\right\|_{L^3_\lambda}\\
	&\le
	C\int_0^1
	\|\delta_{t\ell n}\omega\|_{L^3_\lambda}\,dt
	\le
	C\ell^s\|\omega\|_{B^s_{3,\infty}}
	\int_0^1t^s\,dt
	\le
	C\ell^s\|\omega\|_{B^s_{3,\infty}}.
	\label{eq:velocity-linear-remainder}
\end{split}
\end{align}
Similarly, the isometry of spatial translations on $L^3_\lambda$ gives
\begin{align}\label{eq:velocity-linear-bounds}
\begin{split}
	\left\|\frac{\delta_{\ell n}u}{\ell}\right\|_{L^3_\lambda}
	+\|(\nabla u)n\|_{L^3_\lambda}
	\le
	2\|\nabla u\|_{L^3_\lambda}
	\le C\|\omega\|_{L^3_\lambda}
	\le C\|\omega\|_{B^s_{3,\infty}}.
\end{split}
\end{align}
We first prove \eqref{eq:direct-besov-u}.
Since
$\tr(\nabla u)=\nabla\cdot u=0$,
the two-dimensional Cayley--Hamilton identity
gives
\[
(\nabla u)^2=-\det(\nabla u)I.
\]
Using
\[
\fint_{\mathbb S^1}n_k n_m n_p n_j\,dn
=
\frac18\left(
\delta_{km}\delta_{pj}
+\delta_{kp}\delta_{mj}
+\delta_{kj}\delta_{mp}
\right),
\]
we obtain
\begin{align}\label{eq:trace-linear-cancellation}
\begin{split}
\fint_{\mathbb S^1}
	|(\nabla u)n|^2
	\bigl((\nabla u)n\cdot n\bigr)\,dn
	&=
	\sum_{i,j,k,m,p=1}^2
	(\partial_k u^i)(\partial_m u^i)(\partial_p u^j)
	\fint_{\mathbb S^1}n_k n_m n_p n_j\,dn\\
	&=
	\frac18
	\left[
	\tr\bigl((\nabla u)^\top\nabla u\bigr)
	\tr(\nabla u)
	+2\tr\bigl((\nabla u)^\top(\nabla u)^2\bigr)
	\right]\\
	&=
	-\frac14\det(\nabla u)
	\tr\bigl((\nabla u)^\top\bigr)
	=0.
\end{split}
\end{align}
By \eqref{eq:gradient-multiplier-bounds}
and assumption \eqref{eq:direct-besov-ass}, we have
\begin{align*}
	\E\fint_{\T_\lambda^2}\fint_{\mathbb S^1}
	|(\nabla u)n|^2
	\left|(\nabla u)n\cdot n\right|\,dn\,dx
	\le
	\E\fint_{\T_\lambda^2}|\nabla u|^3\,dx
	\le C\E\|\omega\|_{L^3_\lambda}^3
	\le C\E\|\omega\|_{B^s_{3,\infty}}^3
	<\infty.
\end{align*}
Thus, by
\eqref{eq:trace-linear-cancellation}
and Fubini's theorem, one gets
\begin{align*}
	\E\fint_{\mathbb S^1}\fint_{\T_\lambda^2}
	|(\nabla u)n|^2
	\bigl((\nabla u)n\cdot n\bigr)\,dx\,dn
	=0.
\end{align*}
Expanding the difference of the cubic terms and applying H\"older's inequality, we obtain
\begin{align*}
	\frac{|\overline D(\ell)|}{\ell^3}
	&=
	\left|
	\E\fint_{\mathbb S^1}\fint_{\T_\lambda^2}
	\left(
	\left|\frac{\delta_{\ell n}u}{\ell}\right|^2
	\left(\frac{\delta_{\ell n}u}{\ell}\cdot n\right)
	-|(\nabla u)n|^2
	\bigl((\nabla u)n\cdot n\bigr)
	\right)\,dx\,dn
	\right|\\
	&\le
	C\E\fint_{\mathbb S^1}\fint_{\T_\lambda^2}
	\left(
	\left|\frac{\delta_{\ell n}u}{\ell}\right|
	+|(\nabla u)n|
	\right)^2
	\left|
	\frac{\delta_{\ell n}u}{\ell}-(\nabla u)n
	\right|\,dx\,dn\\
	&\le
	C\E\fint_{\mathbb S^1}
	\left(
	\left\|\frac{\delta_{\ell n}u}{\ell}\right\|_{L^3_\lambda}
	+\|(\nabla u)n\|_{L^3_\lambda}
	\right)^2
	\left\|
	\frac{\delta_{\ell n}u}{\ell}-(\nabla u)n
	\right\|_{L^3_\lambda}\,dn
	\le
	C\ell^s\E\|\omega\|_{B^s_{3,\infty}}^3.
\end{align*}
Taking the supremum over $\nu$ and $\alpha$, one has
\begin{equation}\label{eq:direct-velocity-increment-bound}
	\sup_{\nu,\alpha\in(0,1)}
	\frac{|\overline D(\ell)|}{\ell^3}
	\le
	C\ell^s
	\sup_{\nu,\alpha\in(0,1)}
	\E\|\omega\|_{B^s_{3,\infty}}^3
	\lesssim \ell^s.
\end{equation}
Since $\ell \in(0, 1)$ and $s>0$, then the right-hand side of \eqref{eq:direct-velocity-increment-bound} tends to zero as $\ell \to0.$
This proves \eqref{eq:direct-besov-u}.

We next prove
\eqref{eq:direct-besov-longitudinal}.
Set
$n^\perp=(-n_2,n_1)$.
Since $\{n,n^\perp\}$ is an orthonormal basis, we have
\[
(\nabla u)n\cdot n
+(\nabla u)n^\perp\cdot n^\perp
=\tr(\nabla u)=0.
\]
Hence,
\begin{align*}
	\fint_{\mathbb S^1}
	\bigl((\nabla u)n\cdot n\bigr)^3\,dn
	=
	\fint_{\mathbb S^1}
	\bigl((\nabla u)n^\perp\cdot n^\perp\bigr)^3\,dn
	=
	-\fint_{\mathbb S^1}
	\bigl((\nabla u)n\cdot n\bigr)^3\,dn.
\end{align*}
It follows that
\begin{equation}\label{eq:longitudinal-linear-cancellation}
	\fint_{\mathbb S^1}
	\bigl((\nabla u)n\cdot n\bigr)^3\,dn=0.
\end{equation}
Factoring the difference of cubes and applying H\"older's inequality, we obtain
\begin{align*}
	\frac{|\overline D_\parallel(\ell)|}{\ell^3}
	&=
	\left|
	\E\fint_{\mathbb S^1}\fint_{\T_\lambda^2}
	\left(
	\left(\frac{\delta_{\ell n}u}{\ell}\cdot n\right)^3
	-\bigl((\nabla u)n\cdot n\bigr)^3
	\right)\,dx\,dn
	\right|\\
	&\le
	C\E\fint_{\mathbb S^1}
	\left(
	\left\|\frac{\delta_{\ell n}u}{\ell}\right\|_{L^3_\lambda}
	+\|(\nabla u)n\|_{L^3_\lambda}
	\right)^2
	\left\|
	\frac{\delta_{\ell n}u}{\ell}-(\nabla u)n
	\right\|_{L^3_\lambda}\,dn
	\le
	C\ell^s\E\|\omega\|_{B^s_{3,\infty}}^3.
\end{align*}
Taking the supremum over $\nu,\alpha$, one has
\[
\sup_{\nu,\alpha\in(0,1)}
\frac{|\overline D_\parallel(\ell)|}{\ell^3}
\le
C\ell^s
\sup_{\nu,\alpha\in(0,1)}
\E\|\omega\|_{B^s_{3,\infty}}^3
\lesssim \ell^s.
\]
Letting $\ell\to0$, we complete the proof of \eqref{eq:direct-besov-longitudinal}.

Finally, we prove \eqref{eq:direct-besov-q}.
We first establish
\begin{equation}\label{eq:physical-vorticity-flux-identity}
	\fint_{\T_\lambda^2}
	|\delta_hq|^2\delta_hu\,dx
	=
	\fint_{\T_\lambda^2}
	|\delta_h\omega|^2\delta_hu\,dx
	+
	\kappa^2\fint_{\T_\lambda^2}
	|\delta_hu|^2\delta_hu\,dx.
\end{equation}
For fixed $h\in\R^2$, let $f=\delta_h\psi$.
Then, we have
\[
\delta_hu=\nabla^\perp f,
\quad
\delta_h\omega=\Delta f,
\quad
\delta_hq=\kappa^2f-\Delta f.
\]
Expanding the left-hand side of \eqref{eq:physical-vorticity-flux-identity}, we find that
\begin{align*}
	&\fint_{\T_\lambda^2}
	|\delta_hq|^2\delta_hu\,dx
=\fint_{\T_\lambda^2}
	(\kappa^2f-\Delta f)^2\nabla^\perp f\,dx\\
	&=
	\fint_{\T_\lambda^2}
	(\Delta f)^2\nabla^\perp f\,dx
	+
	2\kappa^2\fint_{\T_\lambda^2}
	f(-\Delta f)\nabla^\perp f\,dx
	+
	\kappa^4\fint_{\T_\lambda^2}
	f^2\nabla^\perp f\,dx.
\end{align*}
Since
\[
\fint_{\T_\lambda^2}
f^2\nabla^\perp f\,dx
=
\frac13\fint_{\T_\lambda^2}
\nabla^\perp(f^3)\,dx
=0,
\]
and integration by parts yields
\begin{align*}
	\fint_{\T_\lambda^2}
	f(-\Delta f)\nabla^\perp f\,dx
	&=
	\fint_{\T_\lambda^2}
	|\nabla f|^2\nabla^\perp f\,dx
	+
	\fint_{\T_\lambda^2}
	f\sum_{j=1}^2
	\partial_jf\,\partial_j\nabla^\perp f\,dx\\
	&=
	\fint_{\T_\lambda^2}
	|\nabla f|^2\nabla^\perp f\,dx
	+
	\frac12\fint_{\T_\lambda^2}
	f\nabla^\perp(|\nabla f|^2)\,dx\\
	&=
	\frac12\fint_{\T_\lambda^2}
	|\nabla f|^2\nabla^\perp f\,dx,
\end{align*}
then we conclude that
\begin{align*}
	\fint_{\T_\lambda^2}
	|\delta_hq|^2\delta_hu\,dx
	&=
	\fint_{\T_\lambda^2}
	(\Delta f)^2\nabla^\perp f\,dx
	+
	\kappa^2\fint_{\T_\lambda^2}
	|\nabla f|^2\nabla^\perp f\,dx\\
	&=\fint_{\T_\lambda^2}
	|\delta_h\omega|^2\delta_hu\,dx
	+
	\kappa^2\fint_{\T_\lambda^2}
	|\delta_hu|^2\delta_hu\,dx.
\end{align*}
Choosing $h=\ell n$ in \eqref{eq:physical-vorticity-flux-identity},
taking the scalar product with $n$,
and then taking expectation and the circle average, we obtain
\[
\overline{\mathfrak D}(\ell)
=
\E\fint_{\mathbb S^1}\fint_{\T_\lambda^2}
|\delta_{\ell n}\omega|^2
(\delta_{\ell n}u\cdot n)\,dx\,dn
+\kappa^2\overline D(\ell).
\]
Applying
H\"older's inequality,
\eqref{besov estimate} and \eqref{eq:gradient-multiplier-bounds} to the first term of the above identity,  we conclude that
\begin{align*}
	&\frac1\ell
	\left|
	\E\fint_{\mathbb S^1}\fint_{\T_\lambda^2}
	|\delta_{\ell n}\omega|^2
	(\delta_{\ell n}u\cdot n)\,dx\,dn
	\right|
	\le
	\E\fint_{\mathbb S^1}
	\|\delta_{\ell n}\omega\|_{L^3_\lambda}^2
	\left\|
	\frac{\delta_{\ell n}u}{\ell}
	\right\|_{L^3_\lambda}\,dn\\
	&\le
	C\E\fint_{\mathbb S^1}
	\|\delta_{\ell n}\omega\|_{L^3_\lambda}^2
	\|\omega\|_{L^3_\lambda}\,dn
	\le
	C\ell^{2s}\E\|\omega\|_{B^s_{3,\infty}}^3.
\end{align*}
Combining this with the estimate for $\overline D(\ell)$
preceding \eqref{eq:direct-velocity-increment-bound}, we have
\begin{align*}
	\frac{|\overline{\mathfrak D}(\ell)|}{\ell}
	&\le
	\frac1\ell
	\left|
	\E\fint_{\mathbb S^1}\fint_{\T_\lambda^2}
	|\delta_{\ell n}\omega|^2
	(\delta_{\ell n}u\cdot n)\,dx\,dn
	\right|
	+\kappa^2\ell^2
	\frac{|\overline D(\ell)|}{\ell^3}
	\le
	C\left(
	\ell^{2s}+\kappa^2\ell^{2+s}
	\right)
	\E\|\omega\|_{B^s_{3,\infty}}^3.
\end{align*}
Taking the supremum over $\nu,\alpha$, we obtain
\[
\sup_{\nu,\alpha\in(0,1)}
\frac{|\overline{\mathfrak D}(\ell)|}{\ell}
\le
C\left(
\ell^{2s}+\kappa^2\ell^{2+s}
\right)
\sup_{\nu,\alpha\in(0,1)}
\E\|\omega\|_{B^s_{3,\infty}}^3
\lesssim \ell^{2s}+\kappa^2\ell^{2+s}.
\]
Letting $\ell\to0$, we prove \eqref{eq:direct-besov-q}
and then we complete the proof of Theorem \ref{thm:direct-besov-obstruction}.\qed

We next turn to the inverse cascade, where the relevant
regularity condition concerns the low-frequency behavior
of the physical vorticity.

\subsection{Proof of Theorem \ref{thm:inverse-besov-obstruction}}
\label{subsec:thm:inverse-besov-obstruction}
Since
$\dot\Delta_j u
=
-\nabla^\perp\Lambda^{-2}\dot\Delta_j\omega,
j\in\Z,$
using the localized multiplier estimate gives
\begin{align*}
	\|\dot\Delta_j u\|_{L^3_\lambda}
	=
	\|\nabla^\perp\Lambda^{-2}\dot\Delta_j\omega\|_{L^3_\lambda}
	\le
	C2^{-j}\|\dot\Delta_j\omega\|_{L^3_\lambda}.
\end{align*}
Thus, we have
\begin{align}
	\|u\|_{\dot B^s_{3,\infty}}
	=
	\sup_{j\in\Z}
	2^{sj}\|\dot\Delta_j u\|_{L^3_\lambda}
	\le
	C\sup_{j\in\Z}
	2^{(s-1)j}\|\dot\Delta_j\omega\|_{L^3_\lambda}
	=
	C\|\omega\|_{\dot B^{s-1}_{3,\infty}}.
	\label{eq:inverse-besov-velocity-bound}
\end{align}
Since $s\in(0,1/3)$,
the difference characterization of homogeneous Besov spaces and
\eqref{eq:inverse-besov-velocity-bound}
yield that for every $\ell>0$, it holds
\begin{align}
	\|\delta_{\ell n}u\|_{L^3_\lambda}
	\le
	C\ell^s\|u\|_{\dot B^s_{3,\infty}}
	\le
	C\ell^s\|\omega\|_{\dot B^{s-1}_{3,\infty}}.
	\label{eq:inverse-besov-increment}
\end{align}
We first prove \eqref{eq:inverse-besov-u}.
By the definition of $\overline D(\ell)$, we have
\begin{align*}
	&\frac{|\overline D(\ell)|}{\ell}
	=
	\frac1\ell
	\left|
	\E\fint_{\mathbb S^1}\fint_{\T_\lambda^2}
	|\delta_{\ell n}u|^2
	\delta_{\ell n}u\cdot n\,dx\,dn
	\right|\\
	&\quad\le
	\frac1\ell
	\E\fint_{\mathbb S^1}\fint_{\T_\lambda^2}
	|\delta_{\ell n}u|^3\,dx\,dn
	=
	\frac1\ell
	\E\fint_{\mathbb S^1}
	\|\delta_{\ell n}u\|_{L^3_\lambda}^3\,dn
	\le
	C\ell^{3s-1}
	\E\|\omega\|_{\dot B^{s-1}_{3,\infty}}^3.
\end{align*}
Taking the supremum over $\nu,\alpha$, we obtain
\begin{equation}\label{eq:inverse-besov-trace-bound}
	\sup_{\nu,\alpha\in(0,1)}
	\frac{|\overline D(\ell)|}{\ell}
	\le
	C\ell^{3s-1}
	\sup_{\nu,\alpha\in(0,1)}
	\E\|\omega\|_{\dot B^{s-1}_{3,\infty}}^3
	\lesssim\ell^{3s-1}.
\end{equation}
Since $s<1/3$, we have $3s-1<0$.
Letting $\ell\to\infty$, we get \eqref{eq:inverse-besov-u}.
Similarly, using $|\delta_{\ell n}u\cdot n|\le|\delta_{\ell n}u|$
and \eqref{eq:inverse-besov-increment},
we obtain \eqref{eq:inverse-besov-longitudinal}. This completes the proof of Theorem \ref{thm:inverse-besov-obstruction}.\qed

\section*{Acknowledgments}
H. Wang's research is supported by the National Natural Science Foundation of China (No.~12471208), the
Natural Science Foundation of Chongqing (No.~CSTB2023NSCQ-MSX0396).

\noindent {\bf Statements and Declarations}

\noindent Conflicts of interest/Competing interests: The authors declare that they have no
competing interests.

\noindent {\bf Data availability}

\noindent Data sharing not applicable to this article as no datasets were generated or analysed during the current study.

\end{document}